\documentclass[a4paper,11pt]{article}
\usepackage[a4paper, bottom=4cm, footskip=1.2cm]{geometry}
\usepackage[utf8]{inputenc}
\usepackage[T1]{fontenc} 
\usepackage[ngerman, english]{babel}
\usepackage{lmodern} 
\usepackage[autostyle]{csquotes}
\usepackage{enumitem}
\usepackage{float}
\usepackage[pdftex,pdfpagelabels,bookmarks,
hyperindex,hyperfigures,hidelinks]{hyperref}

\usepackage{amsmath,amsthm,amssymb,amsfonts} 
\usepackage{mathrsfs}
\usepackage{nicefrac} 
\usepackage{verbatim} 
\usepackage{tikz}
\usetikzlibrary{cd, babel}
\usepackage{extpfeil}
\usepackage{etoolbox}
\usepackage{mathtools}

\makeatletter
\newcommand{\oset}[3][0ex]{%
  \mathrel{\mathop{#3}\limits^{
    \vbox to#1{\kern-1\ex@
    \hbox{$\scriptstyle#2$}\vss}}}}
\makeatother

\usepackage{tabularx}
\usepackage{booktabs}
\usepackage[labelfont=bf,format=plain,justification=raggedright,singlelinecheck=false]{caption}

    \author{Felix Lange}
\date{\today}
\title{Coarse homotopy groups of cones are a shape invariant}

\newcommand{\qeddiamond}{\hfill{$\lozenge$}}
\AtEndEnvironment{definition}{\qeddiamond}
\AtEndEnvironment{remark}{\qeddiamond}

  \theoremstyle{definition}
  \newtheorem{definition}{Definition}[section]

  \newtheorem*{remark}{Remark}
  
  \theoremstyle{plain}
  \newtheorem{theorem}[definition]{Theorem}
    
  \newtheorem{prop}[definition]{Proposition}
  \newtheorem{lemma}[definition]{Lemma}
  \newtheorem{cor}[definition]{Corollary}
  \newtheorem*{theorem*}{Theorem}
  \newtheorem*{lemma*}{Lemma}

  \theoremstyle{remark}
  
  \newtheorem*{notation}{Notation}

\DeclareMathOperator{\id}{id}

\begin{document}
\maketitle
\begin{abstract}
We prove that the coarse homotopy groups of the Euclidean cone $cX$ of a compact metric space $X$ are isomorphic to the Steenrod homotopy groups of $X$. In particular, they are a (strong) shape invariant. This extends the results of Mitchener, Norouzizadeh and Schick for cones of finite simplicial complexes. 
\end{abstract}
\tableofcontents

\begin{table}
\caption{Table of notation}
\begin{tabularx}{\textwidth}{p{0.22\textwidth}X}
\toprule
 $cX$ & Euclidean cone of a compact metric space\\
 $Z_{h}$ & Maximal $\frac{1}{2^{h+1}}$-separated subset of $X$\\
 $\mathcal{U}_{h}$ & Open cover $\cup_{z \in Z_{h}}B(z,\frac{1}{2^h})$ of $X$\\
$|\mathcal{U}|$ & Nerve of the open cover $\mathcal{U}$\\
$\phi_{h}$ & Simplicial maps $\phi_{h}: |\mathcal{U}_{h}| \rightarrow |\mathcal{U}_{h-1}|$ induced by refinement of open covers\\
 $\phi_{l,s}$ &  $\phi_{s+1}\circ \dots \circ \phi_{l}: |\mathcal{U}_{l}| \rightarrow |\mathcal{U}_{s}|$ for $l>s$\\
 $M$ & Inverse mapping telescope of $\{|\mathcal{U}_{h}|, \phi_{h+1}; \mathbb{N}_{0}\}$\\
 $\langle gst(u) \rangle $ &  Open geometric star of a vertex $u\in M$\\
$\mathscr{C}_{\Delta} $ &  Geometric core of the geometric simplex $\Delta$\\
$\mathcal{N}_{\Delta}$ &  Geometric neighbourhood of the geometric simplex $\Delta$\\
$p$ & Projection to the height variable $p: cX\rightarrow [1,\infty)$, $p: M_{X}\rightarrow [1,\infty)$  \\
$p'$ & Projection to the $x$-variable $p': cX\rightarrow X$, $p': M_{X}\rightarrow \coprod_{h\in \mathbb{N}_{0}} |\mathcal{U}_{h}| $ \\ 
$b^H_{\omega_{0},\omega}$ & Change of base ray homomorphism $\pi_{n}^c(Y,\omega_{0})\rightarrow \pi_{n}^c(Y,\omega)$ via the homotopy $H: c[0,1]\rightarrow Y$  \\
  $i_{h}$ & $i_{h}: X \times (2^h,2^{h+1}] \rightarrow |\mathcal{U}_{h}| \times (2^h,2^{h+1}]$ induced by a partition of unity subordinate to $\mathcal{U}_{h}$\\
  $i$ & $i: cX\rightarrow M$ defined piecewise by $\{i_{h}\}_{h\in \mathbb{N}_{0}}$\\
 $R_{h}$ & Coarse map $R_{h}: |\mathcal{U}_{h}| \times (2^h,2^{h+1}] \rightarrow X \times (2^h,2^{h+1}]$ sending vertices to $Z_h$  \\
  $R$ & $R: M\rightarrow cX$ defined piecewise by $\{R_{h}\}_{h\in \mathbb{N}_{0}}$\\
$s_{r}$ & Shrinking map $s_{r}: cX\rightarrow cX$ dividing heights by $2^r$\\
$\mathfrak{q}_{a}$ & Deformation retract of $M$ to height $a$\\
$\mathbf{H}^r$ & Homotopy $I_{p}(cX)\rightarrow cX$ between $\id$ and $s_{r}$\\
$D_{r}$ & Deformation retract $D_{r}: M\rightarrow M$ dividing heights by $2^r$\\
$\mathbf{D}^r$ & Homotopy $I_{p}(M) \rightarrow M$ between $\id$ and $D_{r}$\\
$c_{[a,b]}X$ & Points in $cX$ with height in $[a,b]$\\
$M_{[a,b]}$ & Points in $M$ with height in $[a,b]$\\
$M_{h}$ & Points in $M$ with height $\geq 2^h+1$\\
 $Y \oset{c}{-} L_i$ & CW-complement of $L_i$ in $Y$\\
\bottomrule
\end{tabularx}
\end{table}

\newpage

\section{Introduction}


%


Euclidean cones provide a canonical way to turn compact metric spaces $X$ into coarse spaces $cX$. The cone stretches the metric so that features of $X$ occuring at smaller scales appear further out along the cone, relating coarse invariants such as K-theory of the Roe algebra and coarse cohomology to classical invariants of $X$ \cite{engel2021coronasproperlycombablespaces}\cite{higson1993coarse}. The cone construction is also crucial for the definition of the coarse assembly map in \cite{Bunke_2020}\cite{bunke2020coarse}. Moreover, large classes of groups (eg.\ Gromov-hyperbolic, CAT(0)) are coarsely homotopy equivalent to cones of their suitably defined boundaries \cite{Fukaya_2018}. This fact is extremely useful: for example, the coarse Baum-Connes conjecture is known to be satisfied for cones \cite{higson1995coarse}\cite{Fukaya_2018}. \\

In this article, we prove that the coarse homotopy groups $\pi^c_{n}(cX,c\{x_0\})$ of the Euclidean cone of a compact metric space are isomorphic to the Steenrod homotopy groups $\pi^S_{n}(X,x_0)$ \cite{melikhov2009steenrod}\cite{edwards2006cech}, and are therefore a strong shape invariant. Coarse homotopy groups were introduced by Norouzizadeh in \cite{norouzizadeh2010some}, where it was shown that $\pi_{n}^{c}(cS^m,c\{x_0\}) \cong \pi_{n}(S^m,x_0)$ for all $n\leq m$. Mitchener, Norouzizadeh and Schick extended this result in \cite{mitchener2020coarse} to finite simplicial complexes $(K,x_0)$ by showing that $\pi_{n}^{c}(cK,c\{x_0\})\cong \pi_{n}(K,x_0)$ for all $n\geq 0$. Using different techniques, \cite{weighill2025liftingcoarsehomotopies} proved that for $M$ a compact Riemannian manifold with non-positive sectional curvature, $\pi_{1}^{c}(cM,c\{x_0\})\cong \pi_{1}(M,x_0)$. These prior results are corollaries of ours, and come from the fact that the pro-system describing the shape of a CW complex is constant. \\

Shape invariants have appeared previously in coarse geometry, for example in comparison maps to analytic K-homology  \cite{higson1997c} or Steenrod homology \cite{higson1995coarse}, or in the study of groups admitting $\mathcal{Z}$-structures \cite{guilbault2018properhomotopytypeszboundaries}.  Roughly speaking, shape theory replaces a compact metric space $X$ with an inverse sequence $\{X_h, \phi_{h+1};\mathbb{N}_0\}$ of CW complexes which approximate $X$, allowing one to study spaces with locally poorly-behaved topology. This perspective was developed originally by Borsuk in the 1960s, and later extended by Marde\u{s}i\'{c}, Segal and Morita (see \cite{gevorgyan2021shape} for a review). There has been recent interest in shape theory in an $\infty$-categorical setting \cite{lehner2026shapetheoryinftytopoiinverse}, for example in the study of Bredon sheaf cohomology \cite{arnone2026bredon}.\\

\textbf{Outline of proof:} The results in \cite{mitchener2020coarse} and \cite{weighill2025liftingcoarsehomotopies} both rely on the fact that $X$ is locally well-behaved enough so that $cX$ is a path metric space. These arguments fail in general if $X$ does not have the homotopy type of a CW complex. \\

To deal with arbitrary compact metric spaces $X$, we introduce the object $M$, which is the mapping telescope of the inverse system $\{|\mathcal{U}_{h}|, \phi_{h+1};\mathbb{N}_{0}\}$, where $|\mathcal{U}_h|$ are the nerves of a fixed, cofinal sequence of open covers $\{\mathcal{U}_{h}\}_{h\in \mathbb{N}_{0}}$ with simplicial refinement maps $\phi_{h+1}: |\mathcal{U}_{h+1}|\rightarrow |\mathcal{U}_{h}|$. The idea for this was inspired by Wright, who used a similar construction to prove the coarse Baum-Connes conjecture for spaces with finite asymptotic dimension \cite{wright2005coarse}. There is a map $i: cX\rightarrow M$ defined piecewise via partitions of unity subordinate to $\mathcal{U}_{h}$. For a coarse map $f: c[0,1]^n \rightarrow cX$ representing a class in $\pi^c_{n}(cX,c\{x_0\})$, there exists a shrinking map $s_{r}: cX\rightarrow cX$ such that the composition $is_{r}f$ can be approximated by a continuous, proper, cellular map $\widetilde{is_{r}f}: c[0,1]^n \rightarrow M$. This defines an isomorphism:
\begin{align*}
\pi_{n}^{c}(cX,c\{x_0\}) \cong \pi_{n}^{e}(M,c\{x_0\}), 
\end{align*}
where $\pi_{n}^{e}(M,c\{x_0\})$ denotes the end homotopy groups of $M$ \cite{geoghegan2007topological}. These fit inside a $\varprojlim^1$ sequence, giving us the main result (Theorem \ref{maintheorem}):

\begin{theorem*}  Let $X$ be a compact metric space, $x_0\in X$, $\omega$ the standard parametrisation of $c\{x_0\}$, $n\geq 1$. There is a short exact sequence 
\begin{align*}
0\rightarrow {\varprojlim_h}^1  \pi_{n+1}(|\mathcal{U}_{h}|,x_0) \rightarrow  \pi_{n}^c(cX,\omega) \rightarrow   \varprojlim_h  \pi_{n}(|\mathcal{U}_{h}|,x_0)\rightarrow 0
\end{align*}
corresponding to the nerves $|\mathcal{U}_h|$ of a sequence of open covers $\mathcal{U}_{h}=\cup_{z\in Z_h} B(z,\frac{1}{2^h})$ of metric balls centred on a maximal $\frac{1}{2^{h+1}}$-separated subset $Z_{h}$ of $X$. For $n=0$, there is a short exact sequence of pointed sets 
\begin{align*}
 {\varprojlim_h}^1  \pi_{1}(|\mathcal{U}_{h}|,x_0) \hookrightarrow \pi_{0}^{c}(cX,\omega) \twoheadrightarrow  \varprojlim_h  \pi_{0}(|\mathcal{U}_{h}|,x_0). 
\end{align*}
\end{theorem*}

The term  $\varprojlim_{h} \pi_{n}(|\mathcal{U}_{h}|,x_0)$ is the $n$-th \v{C}ech homotopy group (set for $n=0$) $\check{\pi}_n(X,x_0)$. We can actually already identify $\pi_{n}^{e}(M,c\{x_0\})$ with the Steenrod homotopy groups $\pi^S_{n}(X,x_0)$ of $X$. The formulation of Theorem \ref{maintheorem} has been retained for expositional clarity for newcomers to shape theory. \\

\textbf{Summary of sections:} Preliminaries: We introduce the notions of coarse maps and coarse homotopies. We define the Euclidean cone $cX$ over a compact metric space and list some properties of the simplicial structure on $c[0,1]^n$. We then define coarse homotopy groups and the change of base ray homomorphism. \\

Proof of $\varprojlim^1$ sequence: We introduce the inverse mapping telescope $M$ and set up the definitions (stars, cores, neighbourhoods) required for geometric simplicial approximation, as well as the maps $i: cX\rightarrow M$ and $R: M\rightarrow cX$. Then we introduce the end homotopy groups $\pi^e_{n}(M,\omega)$ and prove the isomorphism  $\pi^c_{n}(cX,c\{x_0\})\cong \pi^e_{n}(M,c\{x_0\})$. The section ends with applying the $\varprojlim^1$ sequence for $\pi^e_{n}(M,c\{x_0\})$ to obtain Theorem \ref{maintheorem}. \\

Shape Theory: This contains a short introduction to shape theory and a list of examples.\\

\textbf{Acknowledgements:} The author acknowledges financial support by the Deutsche Forschungsgemeinschaft DFG through Priority Programme SPP 2026 ``Geometry at Infinity'' (EN1163/5-1, project number 441426261, Macroscopic invariants of manifolds).\\

\textbf{AI use statement}: This article was prepared without the use of generative AI.

\section{Preliminaries} 
\subsection{Coarse maps and homotopies}

\begin{definition} Let $Y,Z$ be proper metric spaces. A map $f: Y\rightarrow Z$ is \textit{coarse} if it is 
\begin{itemize} \item \textit{controlled}: for every $Q>0$ there exists a $T>0$ such that 
\begin{align*}
d_{Y}(x,y)< Q \implies d_{Z}(f(x),f(y))<T,
\end{align*}
\item \textit{proper}: $f^{-1}(B)$ is bounded if $B$ is bounded. 
\end{itemize}
\end{definition}

If $Y$ is additionally a path metric space, $f$ being controlled is equivalent to being \textit{large-scale Lipschitz}: there exists a $L>0$ such that for all $x,y\in Y$:
\begin{align*}
d_{Z}(f(x),f(y))< L d_{Y}(x,y)+L. 
\end{align*} 

\begin{definition} Let $Y$ be a proper metric space and let $p: Y\rightarrow [1,\infty)$ be controlled. We define the coarse cylinder
\begin{align*}
I_p(Y) := \{(x,t)\in Y \times [0,\infty)\,|\, t\leq p(x)\},
\end{align*}
with inclusions $i_0: Y\rightarrow I_p(Y)$ and $i_1: Y\rightarrow I_p(Y)$ given by $i_0(x) = (x,0)$ and $i_1(x) = (x,p(x))$. We give $I_{p}(Y)$ the $l_1$ product metric.
\end{definition}

\begin{definition}
Let $Y,Z$ be proper metric spaces. 
\begin{itemize}
\item A \textit{coarse homotopy} is a coarse map $H: I_p(Y)\rightarrow Z$ for some controlled map $p: Y\rightarrow [1,\infty)$.
\item We call coarse maps $f_0:Y\rightarrow Z$ and $f_1: Y\rightarrow Z$ \textit{coarsely homotopic} if there is a coarse homotopy $H: I_p(Y)\rightarrow Z$ such that $f_0 = H\circ i_0$ and $f_1 = H\circ i_1$.
\item We say that $f: Y\rightarrow Z$ is a \textit{coarse homotopy equivalence} if there is a coarse map $g: Z\rightarrow Y$ such that $f\circ g$ and $g\circ f$ are coarsely homotopic to the respective identities. $Y$ and $Z$ are called \textit{coarsely homotopy equivalent} if there is a coarse homotopy equivalence $f: Y\rightarrow Z$.  
\end{itemize} 
\end{definition}

As an example, two coarse maps $f_{0},f_{1}: Y\rightarrow Z$ are coarsely homotopic if they are \textit{close}: there exists a $Q>0$ such that $d_{Z}(f_0(x),f_1(x))<Q$ for all $x\in Y$. Our definition of coarse homotopy is slightly different, but equivalent, to the definitions in  \cite{mitchener2020coarse} and \cite{bunke2020homotopy}. The notion of two coarse maps being coarsely homotopic is an equivalence relation (Theorem $2.4$ in \cite{mitchener2020coarse}), and is closed under pre- and post-composition with coarse maps.  

\subsection{Cones of compact metric spaces} 

\begin{definition} \cite{heinonen2003geometric} \label{Kuratowski} Let $(X,d)$ be a metric space, $x_0\in X$. Consider the Banach space $C_{b}(X)$ of all bounded functions $X\rightarrow \mathbb{R}$ equipped with the supremum norm. The Kuratowski embedding is defined as
\begin{align*}
\Psi: X&\rightarrow C_{b}(X)\\
\Psi(x)(y) &= d(x,y) - d(x_0,y)
\end{align*}
for $x,y\in X$. It is an isometry onto its image.
\end{definition}

\begin{definition} Let $X$ be a compact metric space which is isometrically embedded into a normed space $\iota: X\rightarrow L$. We define the \textit{Euclidean cone} of $X$ as
\begin{align*}
cX:= \{(h\iota(x),h)\in L \times [1,\infty) \,|\, x\in X, h\geq 1\}.
\end{align*}We equip $cX$ with the metric induced by the ambient norm on $L\times \mathbb{R}$ defined by $\|(h\iota(x),h)\| = \|h\iota (x)\|_{L}+ |h|$. 
\end{definition}

Up to bi-Lipschitz equivalence, $cX$ is independent of the choice of representative in a bi-Lipschitz class of metrics on $X$, the normed space $L$, and the embedding $\iota$. Therefore we can assume that $L = C_{b}(X)$ and $\iota = \Psi$ with $\|\Psi(x)\| < \frac{1}{4}$ for all $x\in X$.  Up to (weak) coarse homotopy equivalence, $cX$ agrees with the definition in \cite{mitchener2020coarse}, and to $\mathcal{O}(X)$ in \cite{Fukaya_2018}\cite{bunke2020homotopy}. \\

\begin{notation} For $(hx,h)\in cX$, we call $h$ the \textit{height} and $x$ the \textit{X-variable}.  Denote by $p: cX\rightarrow [1,\infty)$ the height projection and $p': cX\rightarrow X$ the projection onto $X$. We use the notation
\begin{align*}
c_{[a,b]} X :=\{(hx,h)\in cX \,|\, h\in [a,b]\}, \quad c_{[a,\infty)} X :=  \{(hx,h)\in cX \,|\, h\in [a,\infty)\}. 
\end{align*} 
\end{notation}

By a similar argument to Lemma 2.6 in \cite{mitchener2020coarse}, we can always assume that the map $p$ in the definition of $I_{p}(cX)$ is the height projection. This gives us an isometry $I_{p}(cX) = c(X \times [0,1])$, where $X \times [0,1]$ is equipped with the $l_1$ product metric. \\ 

An extremely useful property of cones is the existence of shrinking maps:

\begin{definition} (Shrinking maps) Let $\gamma: [1,\infty)\rightarrow [1,\infty)$ be a coarse map such that $\gamma(h)\leq h$ for all $h\in [1,\infty)$. We define $s_{\gamma}: cX\rightarrow cX$ as
\begin{align*}
s_{\gamma}: cX&\rightarrow cX\\
(hx,h)&\mapsto (\gamma(h)x, \gamma(h)).
\end{align*}
We call $s_{\gamma}$ the \textit{shrinking map} associated to $\gamma$. 
\end{definition}

The proof of the following lemma is a short computation.

\begin{lemma} \label{shrinkindep} Let $s_{\gamma},s_{\gamma'}$ be two shrinking maps. There is a linear coarse homotopy $G: I_{p}(cX)\rightarrow cX$ between $s_{\gamma}$ and $s_{\gamma'}$.
\end{lemma}

To later define geometric simplicial approximation, we require a simplicial structure on $c[0,1]^n$. In general, if $K \subset \mathbb{R}^N$ is a finite simplicial complex, the induced path metric on $cK$ is bi-Lipschitz equivalent to the subspace metric. $cK$ can be given a simplicial structure corresponding to progressively finer subdivisions of $K$ with increasing height. Refer to \cite{mitchener2020coarse} for details of the construction. We only require the following properties:
\begin{enumerate}
\item The lengths of the edges of $cK$ are contained in a compact interval $[a,b]$ with $0<a<b<\infty$.
\item There are only finitely many strong similarity types (isometry classes up to positive multiplicative constant) of simplices in $cK$.
\item If $L\subset K$ is a subcomplex, then $c(L)$ is a subcomplex of $c(K)$. 
\end{enumerate}
A simplicial complex $K'$ which satisfies the first two properties is called \textit{uniformly bounded}. For any simplicial complex $K'$ equipped with a uniformly bounded path metric induced from a norm on each simplex, a simplicial map $f: c(K)\rightarrow K'$, defined via affine linear extension of a map on vertices, is Lipschitz. 

\subsection{Coarse homotopy groups}

Let $Y$ be a proper metric space. A coarse \textit{base ray} of $Y$ is a coarse map $\omega: [1,\infty)\rightarrow Y$. For example, the base ray $\omega: [1,\infty)\rightarrow cX$ defined as $\omega(t)=(tx_0,t) = (0,t)$ is called the \textit{standard parametrisation of the base ray $c\{x_0\}$}. 

\begin{definition} Let $Y$ be a proper metric space. We define the \textit{$0$-th coarse homotopy set} $\pi_0^c(Y)$ to be the set of coarse homotopy classes of coarse maps from $[1,\infty)$ to $Y$.
\end{definition}

If $Y$ has at least one base ray $\omega$, we can consider the pointed set $\pi^c_{0}(Y,\omega)$ of coarse homotopy classes of coarse maps from $[1,\infty)$ to $Y$ with base point $[\omega]$. 

\begin{definition} Let $Y$ be a proper metric space with coarse base ray $\omega:[1,\infty)\rightarrow Y$. A coarse map $f: c [0,1]^n \rightarrow Y$ is called \textit{base ray preserving} if $f|_{c\partial[0,1]^n} = \omega \circ p$. A \textit{base ray preserving homotopy} between $f$ and $g$ is a coarse map $H:c ([0,1]^n \times [0,1]) \rightarrow Y$ such that
\begin{align*}
 H|_{c(\partial[0,1]^n \times [0,1])} =  \omega \circ p, \quad H|_{c([0,1]^n \times \{0\})} = f, \quad H|_{c([0,1]^n \times \{1\})} = g. 
\end{align*}
For $n\geq 1$ define the \textit{$n$-th coarse homotopy group} $\pi_n^c(Y,\omega)$ to be the set of homotopy classes of coarse, base ray preserving maps $f: (c[0,1]^n, c\partial [0,1]^n)\rightarrow (Y,\omega[1,\infty))$. 
\end{definition}

The product of two elements is defined by coning the standard construction. This turns $\pi^c_{n}(Y,\omega)$ into a group, which is abelian for $n \geq 2$. There is definition of relative coarse homotopy groups $\pi^c_{n}(Y,A,\omega)$ for pairs $(Y,A)$ and a corresponding long exact sequence. Coarse homotopy groups are functorial under coarse maps, and a coarse homotopy equivalence induces isomorphisms for all $n\geq 0$. See  \cite{mitchener2020coarse} and \cite{lange2026coarsehomotopytheoryshape} for proofs (in the general setting of bornological coarse spaces). \\

We now define the change of base ray homomorphism. Identify $c[0,1]^n$ with $c[-1,1]^n$ by the restriction of the linear map on $\mathbb{R}^{n+1}$

 \begin{definition} \label{DefBaserayChange}  Let $f: (c[-1,1]^n, c\partial[-1,1]^n)\rightarrow (Y,\omega_0)$ be a coarse map representing a class $[f]\in \pi_n^c(Y,\omega_0)$ for $n\geq 1$. Let $\omega: [1,\infty)\rightarrow Y$ be another base ray in $Y$ such that $\omega_0$ is coarsely homotopic to $\omega$: ie. there exists a coarse map $H: I_p[1,\infty)\rightarrow Y$ restricting to $\omega_0$ and $\omega$ on $c\{0\}$ and $c\{1\}$ respectively. We define 
 \begin{align*}
 b_{\omega_0,\omega}^H: \pi_n^c(Y, \omega_0) \rightarrow \pi_n^c(Y,\omega)
 \end{align*} as follows (see Figure \ref{fig:defb}):\\

 Let $U = cW := \{(hx_1,\dots,hx_n,h) \subset c[-1,1]^n \,|\, -\frac{1}{2}\leq x_i \leq \frac{1}{2} \, \forall 1\leq i\leq n\}$
be a smaller cone inside $c[-1,1]^n$. Let $\mathfrak{r}: U\rightarrow c[-1,1]^n$ be the height-wise radial multiplication by $2$, $(hx_1,\dots,hx_n,h)\mapsto (2hx_1,\dots,2hx_n,h)$. Define $b^H_{\omega_0,\omega}[f]|_{U}$ as the composition $f \circ \mathfrak{r}$. On $c[-1,1]^n\setminus U$ we have 
\begin{align*}
b^H_{\omega_0,\omega}[f]|_{c[-1,1]^n\setminus U}: c[-1,1]^n\setminus U &\rightarrow Y\\
(h\mathbf{x},h) &\mapsto H(h, h(2\|\mathbf{x}\|_{\infty} - 1)). 
\end{align*}
\begin{figure}[H]
\centering
  \centering
\vspace{-0.5cm}
  \includegraphics[width=0.4\linewidth]{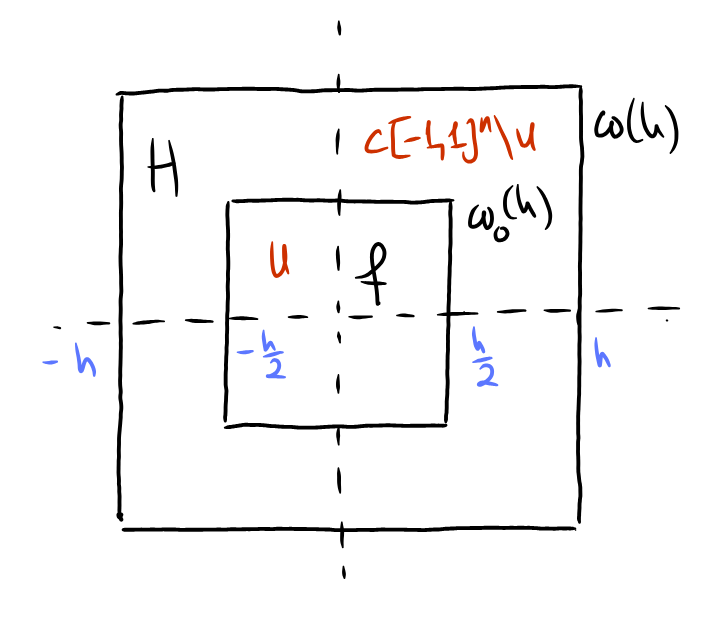}
  \caption{A representative of $b^H_{\omega_0,\omega}[f]$ restricted to height $h$.}
  \label{fig:defb}
\end{figure} 
We call $b^H_{\omega_0,\omega}$ the \textit{change of base ray homomorphism} between $\omega_{0}$ and $\omega$. 
 \end{definition}
  
 \begin{definition} Let $H$ be a coarse homotopy between $\omega_0$ and $\omega_1$, $H'$ a coarse homotopy between $\omega_1$ and $\omega_2$. We define the concatenation of homotopies $H\ast H' :c[0,1] \rightarrow Y$ as 

\[ H\ast H'(h,ht) = \begin{cases} 
          H(h, 2ht) & t \in [0,\frac{1}{2}] \\
          H'(h, h(2t-1)) & t\in [\frac{1}{2},1] \\ 
       \end{cases}
    \]
$H\ast H'$ is a coarse homotopy between $\omega_0$ and $\omega_2$. 
 \end{definition}

The following properties are obtained by coning the standard proofs for the change of base point homomorphism. See \cite{lange2026coarsehomotopytheoryshape} for details. 

\begin{prop}\label{baseddefined} The change of base ray homomorphism $b^H_{\omega_0,\omega}: \pi^c_{n}(Y,\omega_{0})\rightarrow \pi^c_{n}(Y,\omega)$ is well-defined: 
\begin{enumerate}
\item $b^H_{\omega_0,\omega}[f]\in \pi_{n}^{c}(Y,\omega)$ for $[f]\in \pi_{n}^{c}(Y,\omega_{0})$;
\item $b^H_{\omega_0,\omega}[f]$ is independent of the choice of representative $f$;
\item $b^H_{\omega_0,\omega}$ is a group homomorphism;
\item $b^H_{\omega_0,\omega}$ is independent of the choice of representative $H$ in its homotopy class;
\item $b_{\omega_1,\omega_2}^{H'}b_{\omega_0,\omega_1}^{H}= b_{\omega_0,\omega_2}^{H\ast H'}$;
\item $b_{\omega_0,\omega_0}^{\id} = \id$. 
\end{enumerate}
\end{prop}

\begin{remark} Piecing statements $4,5,6$ together we get that $b^H_{\omega_0,\omega}$ is an isomorphism. 
\end{remark}
\section{Proof of $\varprojlim^1$ sequence}

The goal of this section is to prove:

\begin{theorem} \label{maintheorem} Let $X$ be a compact metric space, $x_0\in X$, $\omega$ the standard parametrisation of $c\{x_0\}$, $n\geq 1$. There is a short exact sequence 
\begin{align*}
0\rightarrow {\varprojlim_h}^1  \pi_{n+1}(|\mathcal{U}_{h}|,x_0) \rightarrow  \pi_{n}^c(cX,\omega) \rightarrow   \varprojlim_h  \pi_{n}(|\mathcal{U}_{h}|,x_0)\rightarrow 0
\end{align*}
corresponding to the nerves $|\mathcal{U}_h|$ of a sequence of open covers $\mathcal{U}_{h}=\cup_{z\in Z_h} B(z,\frac{1}{2^h})$ of metric balls centred on a maximal $\frac{1}{2^{h+1}}$-separated subset $Z_{h}$ of $X$. For $n=0$, there is a short exact sequence of pointed sets 
\begin{align*}
 {\varprojlim_h}^1  \pi_{1}(|\mathcal{U}_{h}|,x_0) \hookrightarrow \pi_{0}^{c}(cX,\omega) \twoheadrightarrow  \varprojlim_h  \pi_{0}(|\mathcal{U}_{h}|,x_0). 
\end{align*}
\end{theorem}

\subsection{Geometric setup}

We identify $X$ with its image in $C_{b}(X)$ under $\Psi$ (Definition \ref{Kuratowski}).

\begin{definition} Let $(X,d)$ be a metric space. A subset $Z\subset X$ is \textit{C-separated} if $d(x,y)> C$ for all pairs of distinct points $x,y\in Z$. 
\end{definition}

Let $Z_0 = \{x_0\}$. For $h\in \mathbb{N}$ choose maximal $\frac{1}{2^{h+1}}$-separated subsets $Z_h$ such that $Z_{h}\subset Z_{h+1}$ for all $h$. Consider the open cover $\mathcal{U}_{h}:=\cup_{z\in Z_h} B(z,\frac{1}{2^h})$. Denote by $|\mathcal{U}_{h}|$ the nerve of $\mathcal{U}_h$. We identify points $z\in Z_{h}$ with the vertices $[B(z, \frac{1}{2^h})]$ in $|\mathcal{U}_{h}|$. There are simplicial maps $\phi_{h+1}: |\mathcal{U}_{h+1}| \rightarrow |\mathcal{U}_{h}|$ defined on vertices by the identity on $Z_h\subset Z_{h+1}$ and by sending new points in $Z_{h+1}$ to some $z'  \in Z_h$ with distance $\leq \frac{1}{2^{h+1}}$ away. We define $\phi_{l,s}: |\mathcal{U}_{l}|\rightarrow |\mathcal{U}_{s}|$ for $l>s$ as $\phi_{s+1} \circ \dots \circ \phi_{l-1} \circ \phi_{l}$. 

\begin{definition} The inverse mapping telescope $M$ associated to $(X,x_0)$ is defined as: 
\begin{align*}
M:= \{\ast\} \times [1,2] \cup_{\phi_1} |\mathcal{U}_1| \times [2,4] \cup_{\phi_2} \dots \cup_{\phi_h} |\mathcal{U}_h| \times [2^h,2^{h+1}] \cup_{\phi_{h+1}} \dots
\end{align*}
Each simplex $\sigma$ in $|\mathcal{U}_{h}|$ is given the scaled $l^1$ metric of diameter $1$ and $M$ is equipped with the largest path metric bounded above by the product metric on $\sigma \times [2^h,2^{h+1}]$.
\end{definition}
 $M = \widetilde{M}/_{\sim}$ is the quotient space of 
\begin{align*}
\widetilde{M} = \coprod_{h\in \mathbb{N}_{0}} \widetilde{M}^{h} := \coprod_{h\in \mathbb{N}_{0}} |\mathcal{U}_{h}| \times [2^h,2^{h+1}] 
\end{align*}
under the equivalence relation obtained from the simplicial gluing maps $\phi_{h}: |\mathcal{U}_{h}| \times \{2^h\}\rightarrow |\mathcal{U}_{h-1}| \times \{2^{h}\}$.  Let $\pi: \widetilde{M}\rightarrow M$ denote the quotient map. There are canonical projections $p: M_{X}\rightarrow [1,\infty)$ and $p': M_{X}\rightarrow \coprod_{h}|\mathcal{U}_{h}|$. Since $x_0\in Z_{h}$ for all $h\in \mathbb{N}_{0}$, there is an isometric embedding of $\{x_0\} \times [1,\infty) $ in $M$. We also denote this base ray by $c\{x_0\}$. \\

For technical purposes, we define some retractions. Let $h\in \mathbb{N}$. Define the retraction to the $2^{h}$-th slice 
\begin{align*}
\mathfrak{q}_{2^{h}}: \big\{ \bigcup_{l\geq h} |\mathcal{U}_{l}| \times [2^l,2^{l+1}] \big\} \cup_{\phi_{h}} \big\{ |\mathcal{U}_{h-1}| \times (2^{h-1}, 2^h]\big\} \longrightarrow |\mathcal{U}_{h-1}| \times \{2^h\}
\end{align*}
as $\mathfrak{q}_{2^h}(x,t)=(\phi_{l,h-1}(x),2^h)$ for $t\in [2^l,2^{l+1}], l\geq h$ and as $\mathfrak{q}_{2^h}(x,t) = (x,2^h)$ for $t\in (2^{h-1}, 2^h]$. This passes to the quotient. $\mathfrak{q}_1$ is the retraction to the point $\{\ast\} \times \{1\}$. \\

Let $s\in (2^h,2^{h+1})$. Define the retraction to the $s$-th slice 
\begin{align*}
\mathfrak{q}_{s}: \big\{ \bigcup_{l> h} |\mathcal{U}_{l}| \times [2^l,2^{l+1}] \big\} \cup_{\phi_{h+1}} \big\{  |\mathcal{U}_{h}| \times (2^h, 2^{h+1}] \big\}\longrightarrow |\mathcal{U}_{h}| \times \{s\}
\end{align*}
as $\mathfrak{q}_{s}(x,t) = (\phi_{l,h}(x),s)$ for $t\in [2^l,2^{l+1}]$, $l> h$ and as $\mathfrak{q}_{s}(x,t) = (x,s)$ for $t\in (2^h,2^{h+1}]$.\\

The metric on $M$ induces the quotient topology and is geodesic. Let $x=(u,t)$ and $y = (v,s)$ be in $M$. A geodesic $\gamma_{xy}$ can be written as a concatenation $\sigma_{x}\ast \eta \ast \sigma_{y}^{-1}$ where $\sigma_{x},\sigma_{y}$ are straight downward paths beginning at $x$ and $y$ respectively, and $\eta$ is a geodesic path with image contained in some height slice $l\leq \min\{t,s\}$. Let $r=\min\{t,s\}$. The distance between $x$ and $y$ is
\begin{align*}
 \min \{\min_{2^h<r} \{|t-2^h|+|s-2^h| + d_{2^h}(\mathfrak{q}_{2^h}(x),\mathfrak{q}_{2^h}(y))\}, |t-s| + d_{r}(\mathfrak{q}_{r}(x), \mathfrak{q}_{r}(y))\}, 
\end{align*}
where $d_{2^h},d_{r}$ refer to the restriction of the metric of $M$ to paths at height $2^h$ and $r$ respectively. Note that $d_{2^h} = d_{|\mathcal{U}_{h-1}| \times \{2^h\}}$ due to $\phi_{h}$ being $1$-Lipschitz. These properties are proven in the Appendix of \cite{lange2026coarsehomotopytheoryshape}. \\


Give $M$ the following CW structure:  take the product CW structure on each $|\mathcal{U}_{h}| \times [2^{h},2^{h+1}]$ with vertices at integer heights, delete the cells in $|\mathcal{U}_{h}| \times \{2^h\}$, and redefine the characteristic maps to be compatible with $\phi_{h}$. The metric on $M$ induces the CW weak topology. We require the $l^1$ metric for the following reason:

\begin{lemma}  \label{sphericals} Let $Z$ be a locally finite simplicial complex with a uniform $l^1$ path metric, scaled so that edges have length $1$. Then the distance from a vertex $v$ of $Z$ to a simplex $\sigma$ in the same component of $Z$ is the number of edges in the shortest simplicial path from $v$ to $\sigma$.
\end{lemma}

\begin{proof} Induct on the length $k$ of shortest edge path. A similar proof for the spherical metric is found in Lemma $A.5$ in \cite{wright2005coarse}. 
\end{proof}

\begin{lemma} \label{cstruc} Let $x,y \in M$ with $d(x,y)<Q$ for $Q\in \mathbb{N}$. There exist $x_0,\dots, x_{3Q+5}$ with $x_0= x$ and $x_{3Q+5} = y$ such that $x_i,x_{i+1}$ lie in a common cell in the CW structure of $M$ for any $i = 0,\dots,3Q+4$. 
\end{lemma} 

\begin{proof} Let $\sigma_{x}\ast \eta \ast \sigma_{y}^{-1}$ be a geodesic between $x$ and $y$. $\sigma_{x}$ can be broken up into at most $Q+1$ segments each lying within a cell, and similarly for $\sigma_{y}$. By Lemma \ref{sphericals}, the segment $\eta$ can be split up into $Q+3$ components each lying within a simplex.
\end{proof}

In other words, the coarse structure on $M$ is generated by points lying in a common cell. 

\begin{figure}
    \centering
  \includegraphics[width=0.35\linewidth]{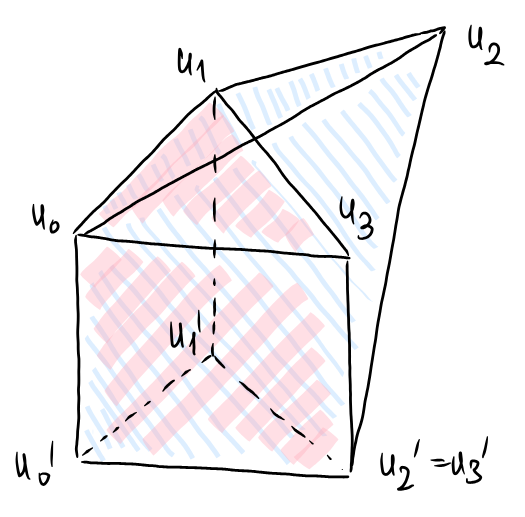}
  \caption{$K:= ([u_0,u_1,u_2] \times I)\cup ([u_0,u_1,u_3] \times I)\cup [u'_0, u'_1, u'_{2}]$. Geometric simplices of $K$ are all subsets of $\{u_0,u_1,u_2,u'_0, u'_1, u'_{2}\}$ and all subsets of $\{u_0,u_1,u_3,u'_0, u'_1, u'_{2}\}$.}
  \label{fig:geomsimpl}
\end{figure}

\begin{definition} (Geometric simplices) Let $\{u_0,\dots,u_m\}$ be vertices in $M$. We say that $[u_0,\dots, u_m]$ is a \textit{geometric simplex} if $\{u_{0},\dots,u_m\}$ is a subset of the vertices in $\sigma \times I$ for some simplex $\sigma$ in $|\mathcal{U}_{h}|$ (see Figure \ref{fig:geomsimpl}). For geometric simplices $\tau,\sigma$, we say that $\tau$ is a \textit{geometric face} of $\sigma$ if the vertices defining $\tau$ are a subset of the vertices defining $\sigma$. 
\end{definition}

\begin{figure}
\centering
\begin{minipage}{.5\textwidth}
  \centering
  \includegraphics[width=.9\linewidth]{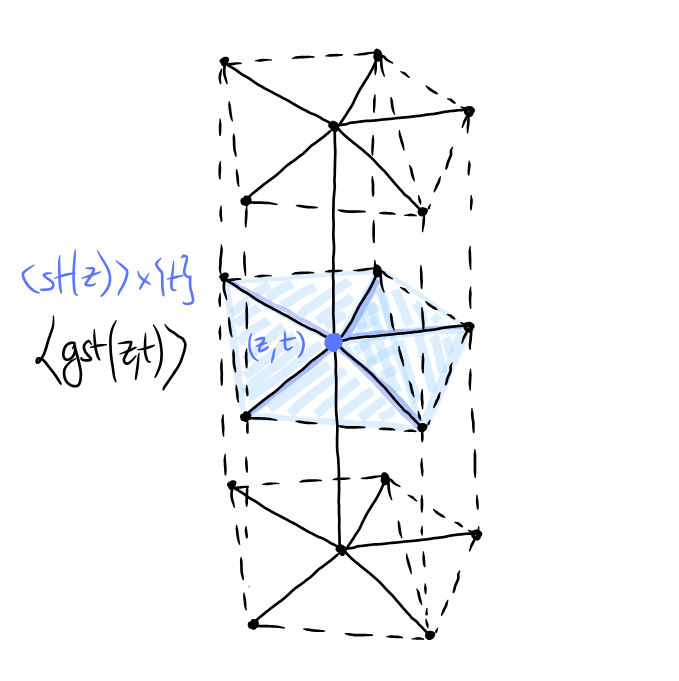}
  \caption{An open geometric star $\langle gst(z,t)\rangle$ for $t=2^h+k$ for $1\leq k<2^h$.}
  \label{fig:starnoglue}
\end{minipage}%
\begin{minipage}{.5\textwidth}
  \centering
  \includegraphics[width=.76\linewidth]{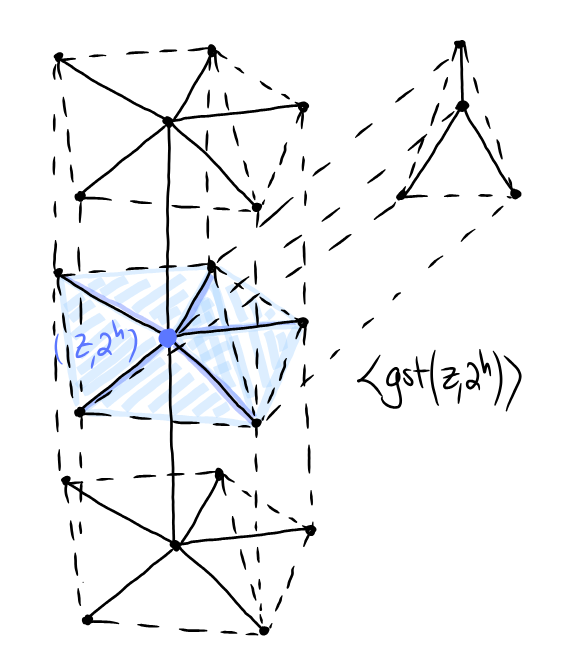}
  \caption{An open geometric star $\langle gst(z,2^h) \rangle$.}
  \label{fig:starglue}
\end{minipage}
\end{figure}

\begin{definition} (Geometric stars) Let $u = (z, 2^h + k)$ be a vertex in $M$. We define the \textit{open geometric star} of $u$ in $M$, denoted by $\langle gst(u)\rangle$, as follows. If $1\leq k< 2^{h}$ we let
\begin{align*}
\langle gst(u)\rangle := \langle st(z)\rangle \times (2^h+k-1, 2^h + k+1), 
\end{align*}
where $\langle st(z)\rangle$ denotes the open star of $z$ in $|\mathcal{U}_{h}|$ (Figure \ref{fig:starnoglue}). If $u=(z,2^h)$ then we define
\begin{align*}
\langle gst(u)\rangle := (\cup_{y\in \phi_{h}^{-1}(z)} \langle st(z)\rangle \times [2^h, 2^h+1)) \bigcup (\langle st(z)\rangle \times (2^{h}-1,2^h]), 
\end{align*} 
where $\langle st(y)\rangle$ is the open star of the vertex $y$ in $|\mathcal{U}_{h}|$ and $\langle st(z)\rangle$ the open star in $|\mathcal{U}_{h-1}|$ (Figure \ref{fig:starglue}).  The \textit{closed geometric star} $|gst(u)|$ is defined as the closure of $\langle gst(u)\rangle$.
\end{definition}

\begin{notation} We denote by $M_{[a,b]}$ the mapping telescope with heights in $[a,b]$. For example, $M_{[2^h,2^{h+1}]}:= (|\mathcal{U}_{h}| \times [2^h,2^{h+1}]) \cup_{\phi_{h}} |\mathcal{U}_{h-1}|$. 
\end{notation}

\begin{lemma} \label{geomsexist} For a set of vertices $\{u_0,\dots u_m\}$, a geometric simplex $[u_0,\dots, u_m]$ exists exactly when $\cap_{i=0}^{m} \langle gst(u_i)\rangle \neq \emptyset$. 
\end{lemma}  

\begin{proof} Let $u_i = (z_i,t_i)$ for $0\leq i\leq m$. Observe that $\cap_{i=0}^{m} \langle gst(u_i)\rangle \neq \emptyset$ only if $|t_i-t_j| \in \{0,1\}$ for all $0\leq i,j\leq m$. If $t_i = 2^h+k$ for some $1\leq k < 2^{h}$ and all $i$ then this condition reduces to $\cap_{i=0}^{m}\langle st(z_i) \rangle \neq \emptyset$, which is equivalent to the existence of a simplex $sp\{z_0,\dots,z_m\}$ in $|\mathcal{U}_{h}|$ spanned by $\{z_0,\dots,z_m\}$. \\

 If $t_i=2^h$ for all $i$ and $\{z_0,\dots,z_{m}\}$ spans a simplex then clearly their geometric stars intersect. Conversely, if $\cap_{i=0}^{m} \langle gst(z_i,t_i) \rangle \neq \emptyset$ it means that either $\cap_{i=0}^{m}\langle st(z_i) \rangle \times (2^h-1, 2^h] \neq \emptyset$ or $\cap_{i=0}^{m}(\cup_{y\in \phi_{h}^{-1}(z_i)} \langle st(y) \rangle \times (2^h, 2^h +1)) \neq \emptyset$. In either case, we conclude that $\cap_{i=0}^{m}\langle st(z_i) \rangle \neq \emptyset$ and therefore $\{z_0,\dots,z_{m}\}$ spans a simplex in $|\mathcal{U}_{h-1}|$. \\

If $t_i\in \{2^h+k, 2^h+k+1\}$ for some $1\leq k <2^{h}$ and all $i$ we are reduced to the condition that $\cap_{i=0}^{m} \langle st(z_i) \rangle \neq \emptyset$. Finally, if $t_i\in \{2^h,2^h+1\}$ and $\cap_{i=0}^{m} \langle gst(z_i,t_i)\rangle \neq \emptyset$ it means
\begin{align*}
\cap_{t_i=2^h+1} \langle st(z_i) \rangle \times (2^h, 2^h+1) \bigcap \cap_{t_j=2^h} \cup_{y\in \phi_{h}^{-1}(z_j)} \langle st(y) \rangle \times (2^h, 2^h+1) \neq \emptyset. 
\end{align*}
Therefore, there exist vertices $y_j\in \phi_{h}^{-1}(z_j)$ for $t_{j} = 2^h$ such that $\cup_{t_{i}=2^h+1} z_i \bigcup \cup_{t_j=2^h} y_j$ span a simplex $\sigma$ in $|\mathcal{U}_{h}|$. We have $\{u_0,\dots, u_m\} \subset \sigma \times I$. The converse follows from the definition of geometric simplices. 
 \end{proof}

\begin{lemma} \label{Lebmetric} For every $k\in \mathbb{N}_{0}$, there exists an $\varepsilon_{k}>0$ such that the open cover of $M_{[1,2^k]}$ by geometric stars has Lebesgue number $\varepsilon_{k}$. 
\end{lemma}

\begin{proof} Let $\varepsilon_0=\frac{1}{4}$. Let $\{\varepsilon_{k}\}_{k\in \mathbb{N}}$ be a strictly positive, decreasing sequence such that for any $U\subset |\mathcal{U}_{k-1}|$ of diameter $<\varepsilon_{k}<\frac{1}{4}$ and $u\in U$, we have $U\subset \langle st(z)\rangle$ for $z$ the closest vertex to $u$. Let $V$ be a set of diameter $<\varepsilon_{k}$ in $M_{[1,2^k]}$. \\

Case 1: $V\subset M\setminus (\cup_{h\in \mathbb{N}} M_{(2^h-\frac{1}{4}, 2^h+\frac{1}{4})})$. In this case, $V$ can be lifted isometrically to some $\widetilde{M}^{h}$. We identify $V$ with its preimage in $\widetilde{M}^{h}$. Pick a point  $x=(u,t) \in V$ and the closest vertex $v=(z,s)$ in $\widetilde{M}^{h}$ to $x$. Since $p'(V)$ has diameter $<\varepsilon_{k}$, we have that $p'(V)  \subset \langle st(z)\rangle$. Furthermore, the heights of points in $V$ are at most $\frac{3}{4}$ from $s$. Therefore, $V\subset \langle gst(v)\rangle$. (If $s=2^h$, we identify $v$ with its image in $M$.) \\

Case 2: $V\cap M_{(2^h-\frac{1}{4}, 2^h+\frac{1}{4})}\neq \emptyset$ for some $h\in \mathbb{N}$. Let $x\in V$. Consider the image $\mathfrak{q}_{2^h}(V)\subset |\mathcal{U}_{h-1}| \times \{2^h\}$. Let  $(z,2^h)$ be the closest vertex in $M$ to $x$. Since $diam(\mathfrak{q}_{2^h}(V))<\varepsilon_{h}$ we have $\mathfrak{q}_{2^h}(V)\subset \langle st(z) \rangle \subset |\mathcal{U}_{h-1}|$. We now argue that $V\subset \langle gst(z,2^h)\rangle$. For points $(u,t)$ with $t\leq 2^h$, we just have $\mathfrak{q}_{2^h}(u,t) = (u,2^h)$ and $|t-2^h|<\frac{1}{2}$ so clearly $(u,t)\in \langle gst(z,2^h)\rangle$. For points $(u,t)$ with $t>2^h$ we have that $\mathfrak{q}_{2^h}(u,t) = (\phi_{h}(u),2^h)\in \langle st(z)\rangle$. Since $\phi_{h}$ is simplicial, there exists $y
\in \phi_{h}^{-1}(z)$ such that $u\in \langle st(y) \rangle\subset |\mathcal{U}_{h}|$. By the definition of geometric stars, $(u,t)\in \langle gst(z,2^h) \rangle $.
\end{proof}

\begin{figure}
    \centering
  \includegraphics[width=0.35\linewidth]{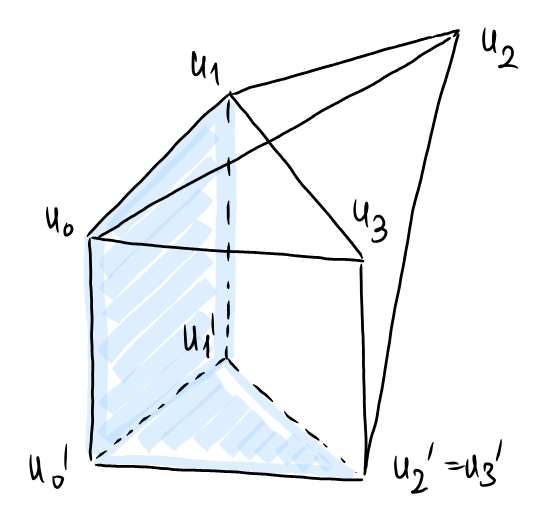}
  \caption{The core $\mathscr{C}_{\Delta} = ([u_0,u_1] \times I)\cup [u'_0,u'_1,u'_{2}]$ of $\Delta:=[u_0,u_1,u'_{2}]$ in $K$.}
  \label{fig:simplapprox1}
\end{figure}

\begin{figure}
    \centering
  \includegraphics[width=0.4\linewidth]{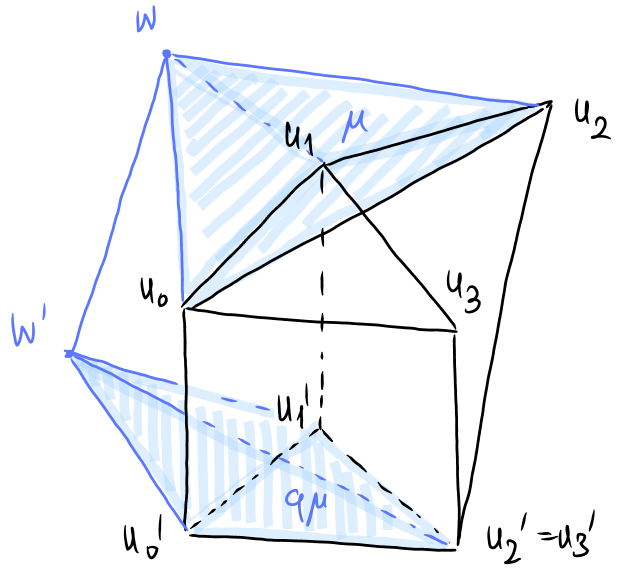}
  \caption{$\mu = [w,u_0,u_1,u_2], q\mu = [w',u'_0, u'_{1},u'_{2}]$. $K' = K\cup (\mu \times I \cup q\mu)$. $K'\subset \mathcal{N}_{\Delta}$.}
  \label{fig:geomneigh}
\end{figure}

\begin{definition} (Cores and neighbourhoods) Let $\Delta = [u_0,\dots, u_m]$ be a geometric simplex.
\begin{itemize}
\item The \textit{geometric core} of $\Delta$, denoted by $\mathscr{C}_{\Delta}$, is defined as follows: if $\Delta$ lies on one height, let $\mathscr{C}_{\Delta} = \Delta$. Otherwise, $\Delta = [x_0,\dots,x_k,w_{k+1},\dots,w_m]$, and we define 
\begin{align*}
\mathscr{C}_{\Delta}:= ([x_0,\dots,x_k] \times I )\cup_{[x_0,\dots,x_k] \times \{0\}} sp\{q(x_0),\dots, q(x_k), w_{k+1},\dots,w_m\},
\end{align*}
where $q$ denotes the projection to the bottom of $\Delta$, ie.\ $q: |\mathcal{U}_{h}| \times \{2^h+k\} \rightarrow |\mathcal{U}_{h}| \times \{2^h+k-1\}$ for some $h\in \mathbb{N}_{0}$ and $1\leq k\leq 2^h$. Note that $q$ can be identified with the identity for $k>1$ and the gluing map $\phi_{h}$ for $k=1$.  See Figure \ref{fig:simplapprox1}.
\item The \textit{geometric neighbourhood} of $\Delta$, denoted by $\mathcal{N}_{\Delta}$, is defined as follows: if $\Delta = [(z_0,2^{h}+k),\dots, (z_m,2^{h}+k)]$ lies on one height, we let 
 \[ \mathcal{N}_{\Delta} := \begin{cases} 
          cl(\cap_{i=0}^{m} \langle st(z_i) \rangle) \times (2^{h}+k-1, 2^{h}+k+1); & 1\leq k< 2^h \\
          \big( cl(\cap_{i=0}^{m} \langle st(z_i) \rangle) \times (2^h-1, 2^h]\big)\bigcup \\
\big( cl(\cap_{i=0}^{m}\cup_{y\in \phi_{h}^{-1}(z_{i})} \langle st(y) \rangle) \times [2^h, 2^h+1)\big);& k=0 \\ 
       \end{cases}  \] 
Note that in this case
\begin{align*}
\bigcap_{i=0}^m \langle gst(u_i) \rangle \subset \mathcal{N}_{\Delta} \subset cl(\bigcap_{i=0}^m \langle gst(u_i) \rangle ). 
\end{align*}
 If $\Delta$ does not lie on one height, we define $\mathcal{N}_{\Delta}$ (see Figure \ref{fig:geomneigh}) as 
\begin{align*}
\mathcal{N}_{\Delta}:=cl(\bigcap_{i=0}^{m} \langle gst(u_i) \rangle),
\end{align*}
the closure of the intersection of geometric stars. 
\end{itemize}
\end{definition}


A geometric simplex can be written in the form $[\sigma,\tau]$, where $\sigma$ is a simplex in some $|\mathcal{U}_{h}| \times \{2^{h}+k\}$ for $1\leq k\leq 2^{h}$ and $\tau$ is a simplex at height $2^{h}+k-1$. If the geometric simplex lies on one height, then either $\sigma$ or $\tau$ is empty. If $\tau\neq \emptyset$, we can write $\mathscr{C}_{[\sigma,\tau]}= (\sigma \times I)\cup sp\{q\sigma,\tau\}$ (we identify $|\mathcal{U}_{h}| \times \{2^{h}+k\} \times [0,1]$ with $|\mathcal{U}_{h}| \times [2^{h}+k-1, 2^h+k]$). \\

A geometric simplex has \textit{type 1} if all its vertices lie on one height, and \textit{type 2} otherwise.  For a simplex $\Delta = [\sigma,\tau]$ of type $2$, we denote by $\mathcal{I}_{0}\mathcal{N}_{\Delta}$ the subset of $\mathcal{N}_{\Delta}$ without the simplices at the height of $\tau$. Likewise, we denote by $\mathcal{I}_{1}\mathcal{N}_{\Delta}$ the subset of $\mathcal{N}_{\Delta}$ without the simplices at the height of $\sigma$.\\

The following are easy observations:

\begin{itemize}
\item If $\Delta'$ is a face of $\Delta$, we have $\mathscr{C}_{\Delta'}\subset \mathscr{C}_{\Delta}$ .
\item If $\Delta'$ is a face of $\Delta$, we have $\mathcal{N}_{\Delta}\subset cl(\mathcal{N}_{\Delta'})$. If $\Delta',\Delta$ are both type $1$ or both type $2$ we have $\mathcal{N}_{\Delta}\subset \mathcal{N}_{\Delta'}$.
\item For a simplex $\Delta = [\sigma,\tau]$ of type 2, a point $(x,t)$ for $t\in (0,1]$ lies in $\mathcal{N}_{\Delta}$ if and only if $x\in \mu$, $\mu$ a simplex which contains $sp\{\sigma, \delta\}$ as a face, for some simplex $\delta$ with $q(\delta) = \tau$. A point $(x,0)$ lies in $\mathcal{N}_{\Delta}$ if and only if $x\in q(\mu)$, $\mu$ a simplex which contains $sp\{\sigma, \delta\}$ as a face, for some simplex $\delta$ with $q(\delta) = \tau$. 
\item For a simplex $\Delta = [\sigma,\tau]$ of type 2 with $\Delta' = [\sigma',\emptyset]$ (resp. $[\emptyset, \tau']$) a face of $\Delta$, we have $\mathcal{I}_{0} \mathcal{N}_{\Delta} \subset \mathcal{N}_{\Delta'}$ (resp. $\mathcal{I}_{1}\mathcal{N}_{\Delta} \subset \mathcal{N}_{\Delta'}$).
\end{itemize}
 We now prove some useful properties about neighbourhoods and cores. 

\begin{lemma} \label{usefulprops} Let $\Delta=[\sigma,\tau]$ be a geometric simplex with $\Delta'=[\sigma',\tau']$ as a face.
\begin{enumerate}
\item There is a deformation retract $H^{\mathscr{C}_{\Delta}}: \mathscr{C}_{\Delta} \times [0,1] \rightarrow \mathscr{C}_{\Delta}$ of $\mathscr{C}_{\Delta}$ to a point. 
\item There is a deformation retract $H^{\mathcal{N}_{\Delta}}: \mathcal{N}_{\Delta} \times [0,1]\rightarrow \mathcal{N}_{\Delta}$ of $\mathcal{N}_{\Delta}$ to a point. 
\item The deformation retract of $\mathcal{N}_{\Delta'}$ restricted to $\mathcal{N}_{\Delta} \cap \mathcal{N}_{\Delta'}$ has image in $\mathcal{N}_{\Delta}$. 
\end{enumerate}
\end{lemma}

\begin{figure}
\centering
  \centering
  \includegraphics[width=0.45\linewidth]{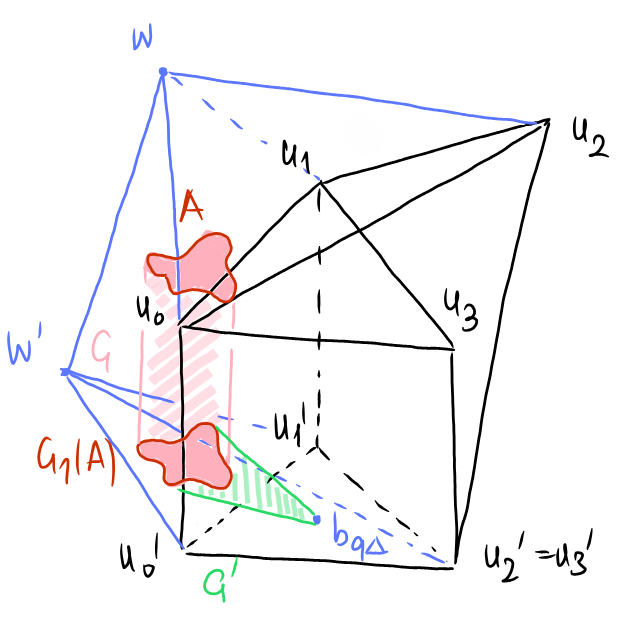}
  \caption{The image of $A \times [0,1]$ under $H^{\mathcal{N}_{\Delta}}$. $\Delta=[u_{0},u_1, u'_{2}] $, $\mu = [w,u_0,u_1,u_2]$,\\$q(\mu) = [w',u'_0, u'_{1},u'_{2}]$.}
  \label{fig:homotopygeosimpl}
\end{figure}

\begin{proof}
\begin{enumerate}
\item If $\Delta$ is type $1$, we take the standard deformation retract of $\Delta$ to its barycentre. Otherwise, define the homotopies
\begin{align*}
H: \mathscr{C}_{\Delta} \times [0,1]&\rightarrow \mathscr{C}_{\Delta}\\
([x,s],t)&\mapsto [x,(1-t)s]\\
([y,0],t)&\mapsto [y,0],\\
H': sp \{q\sigma,\tau\} \times [0,1]&\rightarrow sp \{q\sigma,\tau\}\\
(y,t)&\mapsto (1-t)y + t b_{sp \{q\sigma,\tau\}},
\end{align*}
where $b_{sp \{q\sigma,\tau\}}$ denotes the barycentre of $sp \{q\sigma,\tau\}$. The composition $H\ast (H'\circ (H_{1} \times \id))$ is a deformation retract of $\mathscr{C}_{\Delta}$ to the barycentre of  $sp \{q\sigma,\tau\}$. 

\item If $\Delta = [u_0, \dots, u_m]$ is type $1$, with $u_i=(z_i,t)$ for all $0\leq i\leq m$, we can deformation retract $\mathcal{N}_{\Delta}$ to  $cl(\cap_{i=0}^{m} \langle st(z_{i}) \rangle) \times \{t\}$ (via a homotopy $G$) and then to the barycentre of $[z_{0},\dots, z_m] \times \{t\}$ (via $G'$). \\

If $\Delta = [\sigma, \tau]$ is type $2$, there is a deformation retract (denoted $G$) of $\mathcal{N}_{\Delta}$ to the bottom slice, and then a deformation retract (denoted $G'$) to the barycentre of $sp\{q\sigma,\tau\}$ (see Figure \ref{fig:homotopygeosimpl}). To see that this works, let $(x,t) \in \mathcal{N}_{\Delta}$ for $t\in (0,1]$. $x$ lies in a simplex $\mu$ which contains $sp\{\sigma,\delta\}$ as a face, for some simplex $\delta$ with $q(\delta) = \tau$. Then $q(\mu)$ contains $sp\{q\sigma, \tau\}$ as a face. So the barycentre of $sp\{q\sigma, \tau\}$ can be joined to $q(x)$ by a straight line within $q(\mu)$.  In both cases we let $H^{\mathcal{N}_{\Delta}}: = G\ast (G'\circ (G_{1} \times \id))$. 
\item If $\Delta = [u_0,\dots, u_m]$ is type $1$, then $u_i = (z_i,t)$ for all $0\leq i\leq m$ and $vert \Delta' \subset \{u_0,\dots, u_m\}$. Let $H^{\mathcal{N}_{\Delta'}} = G\ast (G'\circ (G_{1} \times \id))$ be as in point $2$ above.  It is clear that $G_{|\mathcal{N}_{\Delta} \times [0,1]}(\mathcal{N}_{\Delta} \times [0,1]) \subset \mathcal{N}_{\Delta}$. For $G'$, the straight line between $ x \in cl(\cap_{i=0}^{m} \langle st(z_{i}) \rangle) \times \{t\}$ and the barycentre of $\Delta'$ is contained within $cl(\cap_{i=0}^{m} \langle st(z_{i})\rangle) \times \{t\}$ because simplices are convex. The argument for $\Delta'$ being type $2$ is analogous. \\

Suppose that $\Delta = [\sigma, \tau]$ is type $2$ and $\Delta' = [\sigma',\emptyset]$ is type $1$. Then $\mathcal{N}_{\Delta} \cap \mathcal{N}_{\Delta'} = \mathcal{I}_{0}\mathcal{N}_{\Delta} \cap \mathcal{N}_{\Delta'} = \mathcal{I}_{0}\mathcal{N}_{\Delta}$. It is easy to see that $G_{| \mathcal{I}_{0}\mathcal{N}_{\Delta} \times [0,1]}$ has image in $ \mathcal{I}_{0}\mathcal{N}_{\Delta}$. For a point $(x,t)\in \mathcal{I}_{0}\mathcal{N}_{\Delta}$, we have $x\in \mu$, $\mu$ a simplex containing $sp\{\sigma, \delta\}$.  As before, the straight line between $G_{1}(x,t)$ and $b_{\sigma'}$ lies in $\mu \times \{1\} \subset \mathcal{I}_{0}\mathcal{N}_{\Delta}$. The argument for  $\Delta' = [\emptyset,\tau']$ is analogous.
\end{enumerate}
\end{proof}

\begin{remark} We had to define geometric neighbourhoods $\mathcal{N}_{\Delta}$ differently depending on the type of $\Delta$ because if $\Delta$ is type $1$ at height $2^h+1$, the closure $cl(\mathcal{N}_{\Delta})$ includes a gluing slice at height $2^h$, so does not deformation retract to height $2^{h}+1$. 
\end{remark}

We now define the maps $i: cX\rightarrow M$ and $R:M\rightarrow cX$. Let $\rho_{h}= \{\rho_{U}\}_{U\in \mathcal{U}_{h}}$ be a partition of unity subordinate to the cover $\mathcal{U}_{h}$. Define $\varphi_{h}: X\rightarrow |\mathcal{U}_{h}|$ by sending a point $x\in X$ to its image $\sum_{U\in \mathcal{U}_{h}}\rho_{U}(x) [U]$ in barycentric co-ordinates. 

\begin{definition} Consider the maps $i_{h}$, defined as
\begin{align*} 
i_h:X \times (2^{h},2^{h+1}] &\rightarrow |\mathcal{U}_{h}| \times (2^{h},2^{h+1}]\\
(tx,t) &\mapsto (\varphi_{h}(x),t).  \qedhere
\end{align*}
Let $i: cX\rightarrow M$ be the gluing of these maps.
\end{definition}

Observe that $i$ is not continuous, nor necessarily coarse. Nonetheless, it is useful for the following reason:

\begin{lemma} \label{weirdness} Let $Q>0$. There exists a shrinking map $s: cX\rightarrow cX$ such that for any set $V\subset cX$ with diameter $<Q$, the image $i\circ s(V)$ is contained within the open geometric star of a vertex in $M$. 
\end{lemma}
\begin{proof} Let $r\in \mathbb{N}$ be large enough such that $\frac{Q}{2^r}<\frac{1}{4}$. Let $s_r: cX\rightarrow cX$ be the shrinking map that divides everything by $2^r$:

\[ s_r(tx,t) = \begin{cases} 
          (\frac{t}{2^r}x,\frac{t}{2^r}) & t \geq 2^r \\
          (x,1)& t\in [1,2^r]. \\ 
       \end{cases}
    \]

Let $V\subset c_{[2^r,\infty)}X$. Since $s_{r}$ is $\frac{1}{2^r}$-Lipschitz, $diam s_r(V)<\frac{Q}{2^r}$. Assume first that  $s_r(V)\subset X \times [2^h,2^{h+1}]$ for some $h\in \mathbb{N}_{0}$. A calculation shows that the projection $p' s_{r}(V)$ to $X$ has diameter less than the Lebesgue number of  $\mathcal{U}_{h}$. Therefore $i\circ s_r(V)$ is contained within the geometric star of a vertex in $M_{[2^h,2^{h+1}]}$. Otherwise, $s_r(V) \subset X \times (2^{h}-1,2^{h}+1)$ for some $h\in \mathbb{N}_{0}$. In this case,  $p's_r(V)$ has diameter $<\frac{1}{2^{h+1}}$.  So there exists a $z\in Z_{h}$ such that $p's_{r}(V) \subset B(z,\frac{1}{2^{h}}) \subset B(\phi_{h}(z), \frac{1}{2^{h-1}})$. Therefore, $is_{r}(V) \subset \langle gst(\phi_{h}(z), 2^h) \rangle$. \\

If $V$ is not contained in $c_{[2^r,\infty)}X$ then $is_{r}(V) \subset \langle gst(x_0,1) \rangle$. 
\end{proof}

\begin{definition}\label{R}Let $R: M\rightarrow cX$ be defined piecewise as
\begin{align*}
R_{h}:|\mathcal{U}_{h}| \times (2^{h},2^{h+1}] &\rightarrow X \times (2^{h},2^{h+1}], 
\end{align*}
where $R_{h}$ maps points $(z,t)$ with $z\in vert |\mathcal{U}_{h}|$ to $(tz,t)$. For $(x,t) \in |\mathcal{U}_{h}| \times \{t\}$, where $x$ lies in the interior of a simplex $\sigma\subset |\mathcal{U}_{h}|$, we map $(x,t)$ to a point $(ty,t)$ where $y\in \cap_{z\in vert(\sigma)}B(z,\frac{1}{2^h})$. 
\end{definition}

$R$ is coarse. To see this, it suffices to restrict to points lying in a common cell (Lemma \ref{cstruc}).  Let $\sigma \times I \subset M_{[2^{h}+1,2^{h+1}]}$ be a cell. The projection of $R(\sigma \times I)$ to the $X$-variable satisfies $p'R(\sigma \times I) \subset \cup_{z\in vert \sigma} B(z,\frac{1}{2^h})$, which is a set of diameter $<\frac{1}{2^{h-2}}$.  For two points $(tx,t),(sy,s)$ in $R(\sigma \times I)$, we have 
\begin{align*}
\|tx-sy\| +|t-s| \leq |t-s|\|x\| +s \|x-y\| +|t-s| < 1+ 2^{h+1} \frac{1}{2^{h-2}} + 1 = 10. 
\end{align*} 
Now let $\sigma \times I = [z_0,\dots,z_m, \phi_{h}(z_0), \dots, \phi_{h}(z_m)] \subset M_{[2^{h},2^{h}+1]}$ be a cell.  We have that $p'R(\sigma \times I) \subset \cup_{i=0}^{m} B(\phi_{h}(z_i),\frac{1}{2^{h-1}})$, which is a set of diameter $<\frac{1}{2^{h-3}}$. By the same calculation as above, $R(\sigma \times I)$ has diameter $<18$. This shows that $R$ is controlled. It is height preserving, and therefore proper.\\

Let $(tx,t) \in X \times (2^h,2^{h+1}]$. The composition $R \circ i$ sends $(tx,t)$ to a point $(ty,t)$ which is at most distance $\frac{1}{2^{h-1}} \cdot 2^{h+1} = 4$ away.  Therefore, $R \circ i$ is close to the identity.\\

For $(x,t) \in M$, $x$ lies in the interior of a unique simplex $\tau$ in $|\mathcal{U}_{h}|$. We have that $i\circ R(x,t) \in \cap_{z\in vert(\tau)} \langle st(z)\rangle  \times \{t\}$, which is distance at most $1$ from $(x,t)$. Therefore, $i\circ R$ is close to the identity. 

\begin{remark} $R$ is actually a coarse homotopy equivalence (shown in a future article).
\end{remark}

\subsection{End homotopy groups}

\begin{definition} Let $Y$ be a strongly locally finite, path-connected CW complex with continuous proper base ray $\omega: [1,\infty)\rightarrow Y$. For $n\geq 1$ we define the \textit{$n$-th end homotopy group} $\pi_n^e(Y,\omega)$ to be the set of  homotopy classes of continuous, proper, base ray preserving maps 
\begin{align*}
f: ([0,1]^n \times [1,\infty), \partial [0,1]^n \times [1,\infty))\rightarrow (Y,\omega[1,\infty)). 
\end{align*}
We define the \textit{$0$-th end homotopy set} $\pi^e_0(Y,\omega)$ to be the pointed set of homotopy classes of continuous proper maps from $[1,\infty)$ to $Y$, with base point $[\omega]$. 
\end{definition}

End homotopy groups satisfy all the expected properties (eg.\ functoriality, existence of long exact sequence). There is a change of base ray homomorphism, and the results of Proposition \ref{baseddefined} apply if one exchanges ``coarse map'' with ``continuous, proper map'' and ``coarse homotopy'' with ``continuous, proper homotopy''. In the literature (p.$418$ of \cite{geoghegan2007topological}), $\pi_n^e(Y,\omega)$ is called the $n$-th strong homotopy group. The author chooses the name \textit{end} because of the following property:  

\begin{lemma} \label{endname} Let $f,g: ([0,1]^n \times [1,\infty), \partial [0,1]^n \times [1,\infty))\rightarrow (Y,\omega[1,\infty))$ be continuous, proper, base ray preserving maps. Then $[f] = [g] \in \pi^e_{n}(Y,\omega)$ if $f$ and $g$ are base ray preserving properly homotopic when restricted to $[0,1]^n \times [k,\infty)$ for some $k\in [1,\infty)$.  
\end{lemma}

\begin{proof} Define $f_{|}$ as
\begin{align*}
f_{|}: [0,1]^n \times [1,\infty)&\rightarrow Y\\
 (x,h)&\mapsto f(x,h-1+k)
\end{align*}
and analogously for $g_{|}$. We have that $f$ is base ray preserving properly homotopic to $bf_{|}$, where $b$ is a change of base ray homomorphism between two parametrisations of $\omega$. Therefore, $[f] = b[f_{|}] = b[g_{|}] = [g]$. 
\end{proof}

End homotopy groups are related to coarse homotopy groups:

\begin{lemma} \label{endcoarse} Let $Y$ be a strongly locally finite, path-connected CW complex equipped with a proper metric. Let  $\omega: [1,\infty)\rightarrow Y$ be a continuous, coarse base ray and $n\geq 1$. There exists a group homomorphism 
\begin{align*}
\Phi: \pi_{n}^{e}(Y,\omega)&\rightarrow \pi_{n}^{c}(Y,\omega)\\
[f] &\mapsto b_{\omega s,\omega} [f\circ s], 
\end{align*}
where $s: c[0,1]^n \rightarrow c[0,1]^n$ is a continuous shrinking map such that $f\circ s$ is coarse.  
\end{lemma}

\begin{proof} Identify $[0,1]^n \times [1,\infty)$ topologically with $c[0,1]^n$. Let $[f]\in \pi_{n}^{e}(Y,\omega)$. For $h\in \mathbb{N}_{0}$, consider the set $c_{[2^h,2^{h+1}]}[0,1]^n$, the parts of the cone with heights in the interval $[2^{h},2^{h+1}]$.  Since $f$ is continuous, $f_{|c_{[2^h,2^{h+1}]}[0,1]^n}$ is uniformly continuous: there exists a $\delta_{h}>0$ such that 
\begin{align*}
d(x,y)< \delta_{h} \implies d(f(x),f(y))<1. 
\end{align*}
We can assume that $\{\delta_{h}\}_{h\in \mathbb{N}_{0}}$ is a decreasing sequence. Choose an increasing sequence of constants $\{m_{h}\}_{h\in \mathbb{N}_{0}}$ such that $2^{m_{h}}> \frac{1}{\delta_{h}}$.  Let $\gamma$ be the linear extension of the function $2^{h+m_{h}}\mapsto 2^{h}, 2^{h+1+m_{h}}\mapsto 2^{h+1}$ to $[1, \infty)\rightarrow [1,\infty)$ and $s_{\gamma}: c[0,1]^n\rightarrow c[0,1]^n$ the shrinking map associated to $\gamma$. $s_{\gamma}$ is $\delta_{h}$-Lipschitz when restricted to $[0,1]^n \times [2^{h+m_h},2^{h+1+m_{h+1}}]$. The composition $f\circ s_{\gamma}$ satisfies
\begin{align*}
d(x,y)< 1 \implies d(fs_{\gamma}(x),fs_{\gamma}(y))<1. 
\end{align*}
for $x,y \in [0,1]^n \times [2^{m_0},\infty)$. Since $c[0,1]^n$ is a path metric space, $f\circ s_{\gamma}$ is controlled. It is proper because $f$ and $s_{\gamma}$ are proper. The linear change of base ray $b_{\omega s_{\gamma},\omega}$ is coarse. \\

Let $s$ be another choice of continuous shrinking map such that $f\circ s$ is coarse. There is continuous, proper homotopy  $H:c ([0,1]^n \times [0,1]) \rightarrow Y$ between $fs_{\gamma}$ and $fs$. As before, there exists a shrinking map $s_{\eta}: c[0,1]^{n+1}\rightarrow c[0,1]^{n+1}$ such that $H\circ s_{\eta}$ is a coarse homotopy between $fs_{\gamma}s_{\eta}$ and $fs s_{\eta}$. Furthermore, there exists a coarse homotopy $G: c[0,1]^2\rightarrow Y$ such that 
\begin{align*}
G_{| [0,1] \times \{0\}} &= b_{\omega s_{\gamma}s_{\eta},\omega},\\
G_{| [0,1] \times \{1\}} &= b_{\omega ss_{\eta},\omega},\\
G_{| \{0\} \times [0,1]} &= b^{H}_{\omega s_{\gamma}s_{\eta}, \omega s s_{\eta}},\\
G_{| \{1\}\times [0,1]} &= \id_{\omega}. 
\end{align*}We obtain 
\begin{align*}
b_{\omega s_{\gamma},\omega} [fs_{\gamma}]=b_{\omega s_{\gamma}s_{\eta},\omega} [fs_{\gamma}s_{\eta}] = b_{\omega ss_{\eta},\omega}[fss_{\eta}] =  b_{\omega s,\omega}[fs], 
\end{align*}
which shows that $\Phi$ is independent of the choice of shrinking map. A similar argument shows independence of the choice of representative $f$. It is clear that $\Phi$ is a group homomorphism. 
\end{proof}

$\Phi: \pi^e_{0}(Y,\omega)\rightarrow \pi^c_{0}(Y,\omega)$ is defined similarly as $\Phi[\tau] = [\tau \circ s]$. \\

The CW structure on $M$ is strongly locally finite (p.222 of \cite{geoghegan2007topological}). Recall that the map $R: M\rightarrow cX$ is coarse and satisfies $R(\omega) = \omega$ for $\omega = c\{x_0\}$. It therefore induces a morphism $R_{\ast}: \pi_n^c(M,\omega)\rightarrow \pi_{n}^c(cX,\omega)$ for all $n\geq 0$. We define $\lambda: \pi^e_{n}(M, \omega)\rightarrow \pi^c_{n}(cX,\omega)$ as the composition $R_{\ast}\circ \Phi$. 

\subsection{Proof of $\pi^c_{n}(cX,c\{x_0\}) \cong \pi^e_{n}(M,c\{x_0\})$}

\begin{theorem} \label{isoomega} Let $(X,x_0)$ be a compact metric space, $M$ the inverse mapping telescope associated to $X$. Let $\omega = c\{x_0\}$ and $n \geq 1$.  There is a group isomorphism
\begin{align*}
\theta:  \pi_{n}^c(cX,\omega)\rightarrow  \pi_{n}^{e}(M,\omega)
\end{align*} 
with inverse $\lambda: \pi_{n}^{e}(M,\omega) \rightarrow  \pi_{n}^c(cX,\omega)$. For $n=0$, $\lambda$ is an isomorphism of pointed sets. 
\end{theorem}

The goal of this subsection is to prove Theorem \ref{isoomega}. First, let $n \geq 1$.\\

Let us now define $\theta: \pi_n ^{c}(cX,\omega)\rightarrow  \pi^{e}_{n}(M,\omega)$. Let $[f]\in \pi_n^c(cX,\omega)$. Fix a simplicial structure on $[0,1]^n$. Since $c[0,1]^n$ is uniformly bounded and $f$ is controlled, there exists a $Q>0$ such that $diam (f |st(v)|) < Q$ for all closed stars $|st(v)|$ of vertices $v \in c[0,1]^n$. By Lemma \ref{weirdness} there is a shrinking map $s_{r}$ such that for all vertices $v$, $is_{r}  f |st(v)|\subset \langle gst(u_v) \rangle$ for some $u_v \in M$. We say that $is_{r}f$ satisfies the geometric star condition. \\

We define a continuous, coarse map $\widetilde{is_{r}f}: c[0,1]^n \rightarrow M$ by letting $\widetilde{is_{r}f}(v)=u_v$ on vertices and extending skeleta by skeleta as follows. Assume that $\widetilde{is_{r}f}$ is defined on the $(k-1)$-skeleton. Let $\Delta^{k}=[v_0,\dots,v_k]$ be a $k$-simplex. By the geometric star condition, $is_{r}f(\Delta^{k})\subset \cap_{i=0}^{k} \langle gst(u_{v_{i}}) \rangle$. From Lemma \ref{geomsexist}, we have that $[u_{v_{0}}, \dots, u_{v_{k}}]$ is a geometric simplex. By abuse of notation, denote the core of this geometric simplex by $\mathscr{C}_{\Delta^{k}}:= \mathscr{C}_{[u_{v_{0}}, \dots, u_{v_{k}}]}$. Assume that $\widetilde{is_{r}f}|_{\partial \Delta^{k}}(\partial \Delta^k) \subset \mathscr{C}_{\Delta^{k}}$. By Lemma \ref{usefulprops}, there is a deformation retract $H^{\mathscr{C}_{\Delta^{k}}}$ of $\mathscr{C}_{\Delta^{k}}$ to a point. Therefore we can extend $\widetilde{is_{r}f}$ to $\Delta^k$. Let $\Delta^{k+1} = [w_0,\dots,w_{k+1}]$ be a $(k+1)$-simplex with $\Delta^k \subset \Delta^{k+1}$ as a face. Since $[u_{v_{0}}, \dots, u_{v_{k}}]\subset [u_{w_0},\dots,u_{w_{k+1}}]$ we have that $\widetilde{is_{r}f}(\Delta^k)\subset \mathscr{C}_{\Delta^k} \subset \mathscr{C}_{\Delta^{k+1}}$. Therefore the induction step is met, and there is a globally defined map $\widetilde{is_{r}f}: c[0,1]^n \rightarrow M$, which we call the geometric simplicial approximation of $is_{r}f$. \\

The map $\widetilde{is_{r}f}$ is controlled since the image of each simplex is contained in a geometric core. It is proper because $is_{r}f$ is proper. For any vertex $v\in j\partial[0,1]^n \times \{j\}$, we have that  $i s_{r} f |st(v)|\subset \langle gst(x_0,\omega_{r}(j))\rangle$ where $\omega_r(j)$ is an integer with distance $\leq \frac{1}{2}$ to $\frac{j}{2^r}$. Extend $\omega_{r}$ linearly to a map $\omega_{r}: [1,\infty) \rightarrow \{x_0\} \times [1,\infty)$, which we fix for every $r$. We can always choose the simplicial approximation such that $\widetilde{is_{r}f}: (c[0,1]^n, c\partial[0,1]^n)\rightarrow (M,\omega_r)$, where $\widetilde{is_{r}f}_{|c\partial[0,1]^n} = \omega_r\circ p$. Let $H^{r,0}:  c(\{\ast\}\times [0,1]) \rightarrow c\{x_0\}$ be the linear homotopy between $\omega_r$ and $\omega$ and let $b^{H^{r,0}}_{\omega_r,\omega}:  \pi^{e}_{n}(M,\omega_r)\rightarrow \pi^{e}_{n}(M,\omega)$ be the change of base ray homomorphism. We define 
\begin{align*}
\theta: \pi_n ^{c}(cX,\omega)&\rightarrow \pi^{e}_{n}(M,\omega)\\
[f]&\mapsto b^{H^{r,0}}_{\omega_r,\omega}[\widetilde{is_{r}f}]. 
\end{align*}

The well-definedness of $\theta$ is shown in the following two technical propositions and lemmas (\ref{geosa} and \ref{indepwelldefined}). We first observe that the construction of $\widetilde{is_{r}f}$ works for any simplicial complex $K$ and any map $f: K\rightarrow M$ which satisfies the geometric star condition:

\begin{definition} Let $K$ be a simplicial complex, $M$ the inverse mapping telescope associated to the compact metric space $X$. We call a map $g: K\rightarrow M$ \textit{geometrically simplicial} if for every simplex $\sigma \subset K$, $\cup_{v \in vert \sigma} g(v)$ spans a geometric simplex, and $g(\sigma) \subset \mathscr{C}_{ [\cup_{v \in vert \sigma} g(v)]}$. \\

Let $f: K\rightarrow M$ be a (possibly non-continuous) map which satisfies the \textit{geometric star condition}: for all vertices $v\in K$, there exists a vertex $u_{v}\in M$ such that $f|st(v)|\subset \langle gst(u_{v})\rangle $. The \textit{geometric simplicial approximation} of $f$ is a geometrically simplicial map $\tilde{f}$ which is defined on vertices as $\tilde{f}(v)=u_{v}$ and extends to the interior of simplices by deformation retracts of geometric cores.
\end{definition}
\begin{notation} Occasionally we will use $(f)^{\sim}$ instead of $\widetilde{f}$ to denote geometric simplicial approximation. 
\end{notation}

\begin{prop}\label{geosa} (Properties of geometric simplicial approximation) Let $K$ be a locally finite, finite-dimensional simplicial complex, $L$ a subcomplex of $K$. Assume $K$ is equipped with a uniformly bounded path metric which is induced from a norm on each simplex. Let $f:K\rightarrow M$ be a (possibly non-continuous) map which satisfies the geometric star condition and denote by $\tilde{f}:K\rightarrow M$ a geometric simplicial approximation of $f$. 
\begin{enumerate}
\item Let $\tilde{f}':K\rightarrow M$ be another choice of geometric simplicial approximation. $\tilde{f}'$ is continuously homotopic to $\tilde{f}$. If $\tilde{f}'_{|L} = \tilde{f}_{|L}$ then this homotopy fixes the subcomplex $L$. 
\item If $f$ is continuous, then $f$ is continuously homotopic to $\tilde{f}$. If $f_{|L} = \tilde{f}_{|L}$ then this homotopy fixes the subcomplex $L$. 
\item Let $\overline{K}$ be another locally finite, finite-dimensional simplicial complex. Assume $\overline{K}$  is equipped with a uniformly bounded path metric which is induced from a norm on each simplex. Assume that $L$ is also a subcomplex of $\overline{K}$ and there is a bi-Lipschitz homeomorphism $\varphi: (K,L)\rightarrow (\overline{K},L)$ such that $\varphi_{|L}=\id_{L}$. Suppose that $f\circ \varphi^{-1}$ satisfies the geometric star condition with respect to $\overline{K}$. Let $\tilde{f}': \overline{K}\rightarrow M$ denote its geometric simplicial approximation. $\tilde{f}$ is continuously homotopic to $\tilde{f}'\circ \varphi$. If $\tilde{f}_{|L} = (\tilde{f}'\circ \varphi)_{|L}$ then this homotopy fixes the subcomplex $L$.  

\end{enumerate}
Additionally, if $f$ is proper, then all maps in the above points as well as any homotopy between them, are proper. 
\end{prop}

\begin{proof}
\begin{enumerate}

\item Let  $\tilde{f},\tilde{f}'$ be two simplicial approximations of $f: K\rightarrow M$. Give $K \times [0,1]$ the product simplicial structure and let $pr: K\times [0,1] \rightarrow K$ denote the projection to $K$. We show that a simplicial approximation of $f\circ pr: K \times [0,1]\rightarrow M$ is a homotopy between $\tilde{f}$ and $\tilde{f}'$. We identify $K$ with $K \times \{0\}$ and label copies in $K \times \{1\}$ with primes. Let $v$ be a vertex in $K \times \{0\}$.  
\begin{align*}
f \circ pr|st(v,K\times [0,1])| \subset f|st(v,K)| \subset \langle gst(\tilde{f}(v)) \rangle. 
\end{align*} 
Similarly for a vertex $v' \in K \times \{1\}$, we have $f \circ pr|st(v',K\times [0,1])| \subset f|st(v,K)| \subset \langle gst(\tilde{f}'(v)) \rangle$. This shows that $f\circ pr$ has a simplicial approximation, defined on vertices as $\widetilde{f\circ pr}(v)= \tilde{f}(v)$ and $\widetilde{f\circ pr}(v')= \tilde{f}'(v)$. It is clear that $\widetilde{f\circ pr}$ restricts to $\tilde{f}$ on $K \times \{0\}$ and $\tilde{f}'$ on $K \times \{1\}$. If $\tilde{f}_{|L} = \tilde{f}'_{|L}$ we can choose $\widetilde{f\circ pr}$ to fix the subcomplex $L$ by inducting only over simplices not contained in $L \times [0,1]$.
\item Consider a map $f: K\rightarrow M$ which satisfies the geometric star condition. Let $\tilde{f}(v_i) = u_{v_i}$. In the product simplicial structure on $K \times [0,1]$ we want to extend the map $H$ which we fix to be $f$ on $K\times \{0\}$ and $\tilde{f}$ on $K\times \{1\}$. Let  $\sigma = [v_0, \dots, v_{j-1}, v_j, v'_j, v'_{j+1}\dots, v'_{m}]$ (or some subset of vertices thereof) be a simplex in $K\times [0,1]$ which does not lie entirely in $K \times \{0,1\}$. We have that $H(v_i) = f(v_i)$ for $0\leq i\leq j$ and $H(v'_i) = u_{v_i}$ for $j\leq i\leq m$.  \\

Consider now the closed star of $pr(\sigma)$ in $K$, denoted by $|st(pr \sigma)|$, consisting of all simplices which contain $pr(\sigma)$ as a face. By assumption we have
\begin{align*}
f (pr \sigma) \subset f \bigcap_{v \in vert |st(pr \sigma)|} |st(v)| \subset  \bigcap_{v \in vert |st(pr \sigma)|} \langle gst(\tilde{f}(v)) \rangle.
\end{align*}
Therefore, the geometric simplex spanned by the vertices $\cup_{v \in vert |st(pr \sigma)|}\tilde{f}(v)$ exists. We denote the geometric neighbourhood of $[\cup_{v \in vert |st(pr \sigma)|}\tilde{f}(v)]$  by $\mathcal{M}_{\sigma}$. Assume that for every face $\tau \subset \partial \sigma$,  $H_{|\tau}$ lies within the intersection of geometric neighbourhoods $\mathcal{M}_{\sigma} \cap \mathcal{N}_{\tilde{f}pr \sigma} $, where $\mathcal{N}_{\tilde{f}pr \sigma}$ denotes the geometric neighbourhood of $[\cup_{v\in vert pr(\sigma)} \tilde{f}(v)]$. Note that this is automatically true for faces in $K \times \{0,1\}$: for $\tau\subset K \times \{0\}$ (which we identify with $pr(\tau) \subset K$) we have that 
\begin{align*}
f(\tau) \subset f(\bigcap_{v \in vert |st(\tau)|} |st(v)|) \subset \bigcap_{v\in vert |st(\tau)|}\langle gst (\tilde{f}(v))\rangle \subset \bigcap_{v\in vert |st(pr \sigma)|}\langle gst (\tilde{f}(v))\rangle \\
\subset \mathcal{M}_{\sigma} \cap \mathcal{N}_{\tilde{f}pr \sigma}.
\end{align*} 
Likewise, for $\tau\subset K \times \{1\}$ we have that 
\begin{align*}
\tilde{f}(\tau) \subset \mathscr{C}_{\tilde{f}\tau} \subset  \mathscr{C}_{\tilde{f} |st(pr \sigma)|}\cap \mathscr{C}_{\tilde{f} pr \sigma} \subset  \mathcal{M}_{\sigma} \cap \mathcal{N}_{\tilde{f}pr \sigma}.
\end{align*} 
Recall that $\mathcal{N}_{\tilde{f}pr \sigma}$ deformation retracts to a point, such that the homotopy restricted to $\mathcal{M}_{\sigma}\cap \mathcal{N}_{\tilde{f}pr \sigma}$ has image in $\mathcal{M}_{\sigma}\cap \mathcal{N}_{\tilde{f}pr \sigma}$. Therefore, we can extend $H$ to the interior of $\sigma$. Now, for the induction step, suppose $\sigma \subset \partial\sigma'$ is a face on the boundary of $\sigma'$. We have the following sequence of inclusions:
\begin{align*}
pr \sigma \subset pr \sigma' \subset |st(pr \sigma')| \subset |st(pr \sigma)|. 
\end{align*}
This gives us the inclusions $\mathcal{M}_{\sigma} \subset cl(\mathcal{M}_{\sigma'}), \mathcal{M}_{\sigma'}\subset cl(\mathcal{N}_{\tilde{f}pr \sigma'})$ and $\mathcal{N}_{\tilde{f}pr \sigma'}\subset cl(\mathcal{N}_{\tilde{f}pr \sigma})$, where we can remove the closures if the two geometric neighbourhoods are of the same type. There is at most one change of type in this chain, but even if there were, we know that $\mathcal{N}_{\tilde{f} pr \sigma} \cap \mathcal{M}_{\sigma}$ is contained in $\mathcal{I}_{\ast}\mathcal{M}_{\sigma} $, where $\ast \in \{0,1\}$ depends on the height of $\tilde{f} pr \sigma$, ie. we cannot lie in the boundary component in a neighbourhood of a simplex of type $2$ not present in the neighbourhood of a simplex of type $1$. Therefore, we have 
\begin{align*}
\mathcal{N}_{\tilde{f} pr \sigma} \cap \mathcal{M}_{\sigma} \subset \mathcal{N}_{\tilde{f} pr \sigma'} \cap \mathcal{M}_{\sigma'}. 
\end{align*}

By induction on dimension, there is a homotopy $H: K\times [0,1] \rightarrow M$ between $f$ and $\tilde{f}$. If $f_{|L} = \tilde{f}_{|L}$ we can choose $H$ to fix the subcomplex $L$ by inducting only over simplices not contained in $L \times [0,1]$. If $f$ is proper, then $H$ is proper.\\

\item  The proof uses the relative simplicial approximation theorem \cite{zeeman1964relative}, which is applicable to $\varphi$ since the cover by open stars in $\overline{K}$ has strictly positive Lebesgue number and the diameter of simplices in $K$ approaches $0$ with iterated barycentric subdivision. Therefore there exists a map $g: K_{s}\rightarrow \overline{K}$, simplicial with respect to the $s$-th barycentric subdivision $K_{s}$ relative to $L$, which is homotopic to $\varphi$ keeping $L$ fixed. One then shows that $\tilde{f}$ is homotopic to $\tilde{f}'\circ g$ keeping $L$ fixed. Details can be found in Proposition 3.23. of \cite{lange2026coarsehomotopytheoryshape}. 
\end{enumerate} 
\end{proof}

We now show that $\theta$ is well-defined and independent of choices. We identify the set  $c[0,1]^n$ with $c[-1,1]^n$ occasionally to make change of base ray homomorphisms easier to write.

\begin{lemma} (Well-definedness of $\theta$) \label{indepwelldefined} Let $[f]\in \pi^c_{n}(cX,\omega)$. Then $\theta[f]$ is invariant under 
\begin{enumerate}
\item the choice of simplicial approximation $\widetilde{is_{r}f}$, 
\item the choice of shrinking map $s_{r}$ for sufficiently large $r$, 
\item the choice of representative $f$. 
\end{enumerate}
\end{lemma}

\begin{proof}
\begin{enumerate}
\item Suppose we have $f: (c[-1,1]^n,c\partial [-1,1]^n)\rightarrow (cX,\omega)$ and two simplicial approximations $\widetilde{is_{r}f},\widetilde{is_{r}f}'$ of $i s_{r} f$ which agree with $\omega_r$ on the boundary. By point 1 of Proposition \ref{geosa} they are homotopic via a continuous, proper, base ray preserving homotopy. Therefore $b_{\omega_r,\omega}[\widetilde{is_{r}f}] = b_{\omega_r,\omega}[\widetilde{is_{r}f}']$. 
 
\item Let $s_{1}: cX\rightarrow cX$ be the shrinking map that divides by $2$. By Lemma \ref{shrinkindep} there is a coarse homotopy $\mathbf{H}^{1}: I_{p}(cX)\rightarrow cX$ between $\id$ and $s_{1}$.  Take the product simplicial structure on $[0,1]^n \times [0,1]$. Then $c([0,1]^n \times [0,1])$ is a uniformly bounded simplicial complex with $c([0,1]^n \times \partial [0,1])$ as a subcomplex. We define:
\begin{align*}
G: c([0,1]^n\times [0,1])&\rightarrow cX\\
(h\mathbf{x},h,ht)&\mapsto \mathbf{H}^{1}(f(h\mathbf{x},h), pf(h\mathbf{x},h)t); 
\end{align*}
that is, on each time slice $ht$ we apply $f$, then take the point along the homotopy $\mathbf{H}^{1}$ with appropriate rescaling with $p: cX\rightarrow [1,\infty)$. $G$ is a coarse homotopy from $f$ to $s_{1} f$. As before, there exists a $Q>0$ such that $G|st(v)|$ has diameter $<Q$ for all vertices $v\in c[0,1]^{n+1}$, and a $r$ large enough so that $i s_{r} G$ has a simplicial approximation $\widetilde{is_{r}G}$. Observe that $\widetilde{is_{r}G}_{|c([0,1]^n \times \{0\})}$ and $\widetilde{is_{r}G}_{|c([0,1]^n \times \{1\})}$ are simplicial approximations of $i s_{r}  f$ and $i s_{r+1} f$ respectively. Since $\widetilde{is_{r}G}_{|c(\partial [0,1]^n \times [0,1])}$ can be chosen to have image in $\omega$, we obtain $b_{\omega_{r},\omega}[\widetilde{is_{r}f}] = b_{\omega_{r+1},\omega}[\widetilde{is_{r+1}f}] \in \pi_{n}^{e}(M,\omega)$. By replacing $r$ by $r+1$, we can inductively show that  $b_{\omega_{r'},\omega}[\widetilde{is_{r'}f}] = b_{\omega_{r},\omega} [\widetilde{is_{r}f}]$ for all $r'\geq r$. 

\item Let $[g]=[f]$ in $\pi_n^c(cX,\omega)$. There is a coarse homotopy $H: (c[0,1]^{n+1}, c(\partial [0,1]^{n}\times [0,1]))\rightarrow (cX,\omega)$ which restricts to $f$ and $g$ on $c([0,1]^n \times \{0\})$ and $c([0,1]^n \times \{1\})$ respectively. There exists a $r$ large enough so that $i s_{r} H$ has a simplicial approximation $\widetilde{is_{r}H}$.  We can assume that $r$ is larger than the constants for $f$ and $g$ from point 2 of this lemma. $\widetilde{is_rH}_{|c([0,1]^n \times \{0\})}$ and $\widetilde{is_{r}H}_{|c([0,1]^n \times \{1\})}$ are simplicial approximations of $i  s_{r}  f$ and $i  s_{r}  g$ respectively.  After changing base rays we obtain $b_{\omega_r,\omega}[\widetilde{is_{r}f}] = b_{\omega_r,\omega}[\widetilde{is_rg}]$. 
\end{enumerate}
\end{proof}

\begin{figure}[H]
\centering
  \centering
  \includegraphics[width=0.6\linewidth]{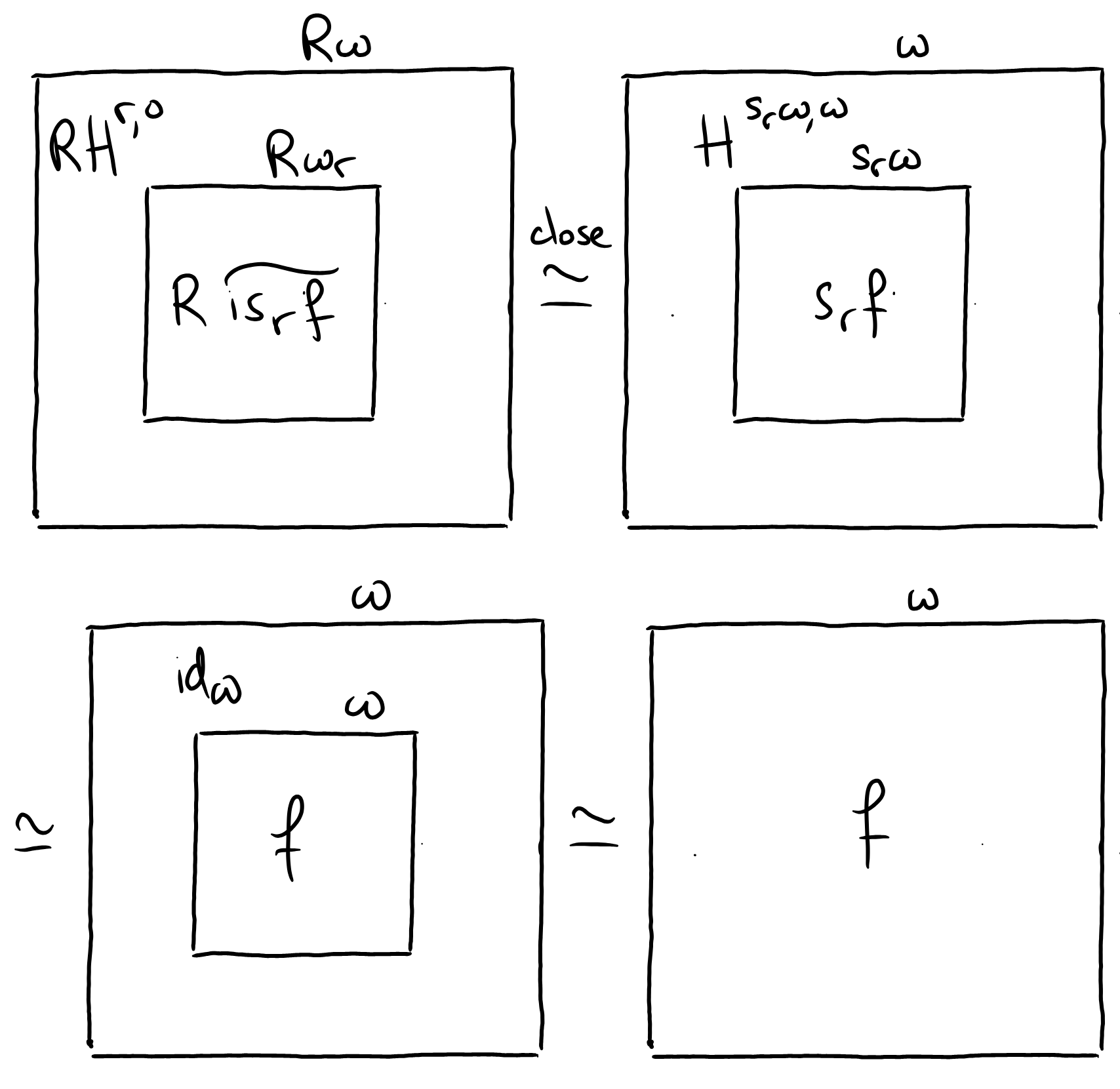}
  \caption{A representative of $\lambda\theta[f]$.}
  \label{fig:isolip2}
\end{figure}

Now we resume the proof of Theorem \ref{isoomega}. Let $[f] \in \pi_{n}^{c}(cX,\omega)$. Since $b_{\omega_{r},\omega} \widetilde{is_{r}f}$ is already coarse, $\lambda \theta[f] = R_{\ast} b_{\omega_{r},\omega} [\widetilde{is_{r}f}]$. This is represented by a map (Figure \ref{fig:isolip2}) which is $R \circ \widetilde{i s_{r} f}\circ \mathfrak{r}$ when restricted to the set $U = \{(h\mathbf{x},h)\,|\, \mathbf{x}\in [-\frac{1}{2}, \frac{1}{2}]^n\}$ and is the linear homotopy from $\omega_{r}$ to $\omega$ on its complement via $RH^{r,0} = H^{r,0}$, ie.
\begin{align*}
b^{H^{r,0}}_{\omega_r,\omega}: c[-1,1]^n\setminus U &\longrightarrow cX\\
(h\mathbf{x},h) &\longmapsto H^{r,0} (h, h(2\|\mathbf{x}\|_{\infty}-1)). 
\end{align*}
Since $is_{r}f$ is close to its geometric simplicial approximation and $R$ is coarse, $R\widetilde{is_{r}f}$ is close to $Ris_{r}f$. We know that $Ri$ is close to the identity, and therefore on $U$, we can replace the map $R \circ \widetilde{i s_{r} f}\circ \mathfrak{r}$ by $s_{r} f\circ \mathfrak{r}$.  On the complement of $U$, the linear homotopy $H^{s_{r}\omega,\omega}$ between $s_{r}\omega$ and $\omega$ is close to $H^{r,0}$ (this follows from $|\omega_{r}(h) - \frac{h}{2^r}|<1$). Putting it together, $R_{\ast} b_{\omega_r,\omega}[\widetilde{i s_{r} f}] = b_{s_{r}\omega,\omega}[s_{r}f]$. Since $s_{r}f$ is coarsely homotopic to $f$, we have  
\begin{align*}
b_{s_{r}\omega,\omega} [s_{r}f]=b_{\omega,\omega} [f] = [f]. 
\end{align*}
Therefore, $\lambda\circ \theta = \id$.
For the composition $\theta\circ \lambda$ we require the following lemma:

\begin{lemma} \label{goodshrink} For any continuous, proper map $f: c[0,1]^n\rightarrow M$, there exists a continuous, coarse shrinking map $s_{\gamma}: c[0,1]^n\rightarrow c[0,1]^n$ such that $f\circ s_{\gamma}$ satisfies the geometric star condition when restricted to some $[0,1]^n \times [2^j,\infty)$. 
\end{lemma}

\begin{proof} Consider the set $S_{h}:= [0,1]^n \times [1,2^{h+1}+1]\subset c[0,1]^n$. The restriction $f_{|S_{h}}$ is uniformly continuous and has image in $M_{[1,2^{k}]}$ for some $k \in \mathbb{N}_{0}$. By Lemma \ref{Lebmetric} there exists a $\delta_{h}>0$ such that for any set $U\subset S_{h}$ of diameter $<\delta_{h}$, 
\begin{align*}
f(U)\subset \langle gst(z_{U}, t_{U}) \rangle
\end{align*}
for some vertex $(z_{U}, t_{U})$. We can assume that $\{\delta_{h}\}_{h\in \mathbb{N}_0}$ is a decreasing sequence. \\

Let $D$ be the maximal diameter of $|st(v)|$ for vertices $v\in c[0,1]^n$. Choose an increasing sequence of constants $\{m_{h}\}_{h\in \mathbb{N}_0}$ such that $\frac{D}{2^{m_h}}<\delta_{h+1}$. Let $\gamma$ be the linear extension of the function $2^{h+m_{h}}\mapsto 2^h, 2^{h+1+m_h}\mapsto 2^{h+1}$ and $s_{\gamma}$ the associated shrinking map. $s_{\gamma}$ is $\frac{1}{2^{m_{h-1}}}$-Lipschitz when restricted to the simplicial neighbourhood of $[0,1]^n \times [2^{h+m_h}, 2^{h+1+m_{h+1}}]$. Therefore, for a vertex $v\in [0,1]^n \times [2^{h+m_h}, 2^{h+1+m_{h+1}}]$, we have 
\begin{align*}
diam (s_{\gamma} |st(v)|) <\frac{D}{2^{m_{h-1}}}<\delta_{h}
\end{align*} 
and $s_{\gamma} |st(v)| \subset S_{h}$. Therefore, $f\circ s_{\gamma}$ restricted to $[0,1]^n \times [2^{1+m_1},\infty)$ satisfies the geometric star condition.  \\
\end{proof}

\begin{figure}
\centering
  \centering
  \includegraphics[width=0.6\linewidth]{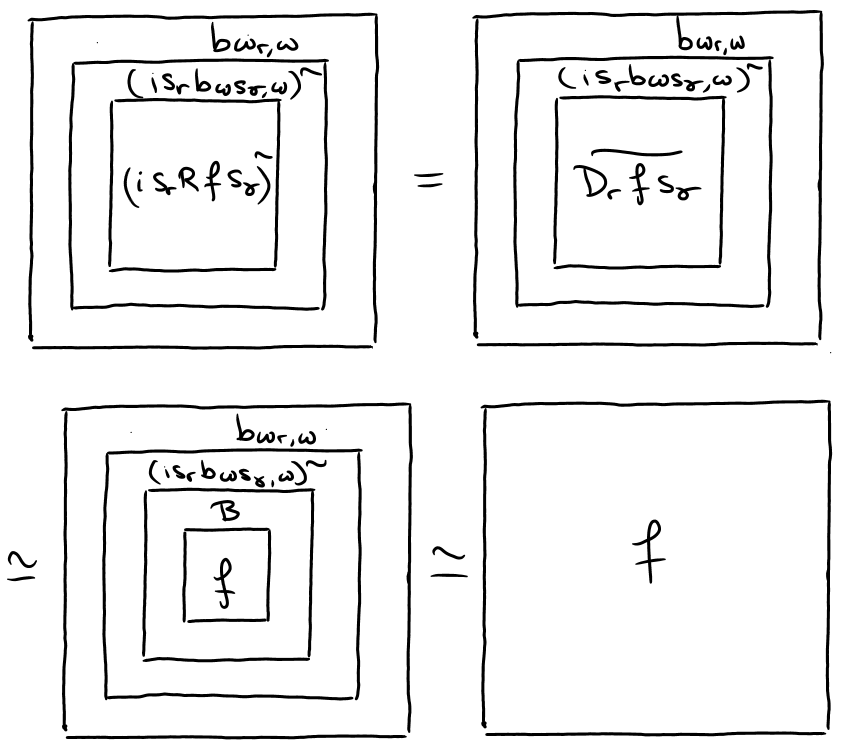}
  \caption{A representative of $\theta\lambda[f]$ above height $2^{j}$.}
  \label{fig:isolip3}
\end{figure}

 Resuming the proof that $\theta\circ \lambda = \id$, let $f: (c[-1,1]^n,c\partial[-1,1]^n)\rightarrow (M,\omega)$ be a continuous, proper map representing a class in $\pi_{n}^{e}(M, \omega)$.  By Lemma \ref{goodshrink}, there exists a $j\in \mathbb{N}$ and a shrinking map $s_{\gamma}: c[-1,1]^n\rightarrow c[-1,1]^n$ such that for a vertex $v\in c_{[2^j,\infty)}[-1,1]^n$, we have that $fs_{\gamma}|st(v)| \subset \langle gst(z_v,t_v) \rangle$, for some vertex $(z_v,t_v)$. The class $\theta\lambda [f]$ is given by (see Figure  \ref{fig:isolip3}) 
\begin{align*}
b^{H^{r,0}}_{\omega_r,\omega}[(is_{r}R(b_{\omega s_{\gamma},\omega}fs_{\gamma}))^{\sim}]. 
\end{align*}

Choose a simplicial structure on $[-1,1]^n$, denoted $\overline{[-1,1]^n}$, such that $c\overline{[-1,1]^n}$ is a rescaled copy of our fixed simplicial structure on $c[-1,1]^n$ on the set $U$, and such that $c\partial \overline{[-1,1]^n} = c\partial[-1,1]^n$. The set-wise identity is a bi-Lipschitz homeomorphism $c[-1,1]^n\rightarrow c\overline{[-1,1]^n}$; by point 3 of Proposition \ref{geosa} it suffices to take the simplicial approximation with respect to $c\overline{[-1,1]^n}$, and we can choose $r$ large enough so this exists. \\

Let $(z_{v},t_{v})$ be a vertex in $|\mathcal{U}_{h}| \times (2^{h},2^{h+1}) \subset M$. The image of $R \langle gst(z_{v}, t_{v})\rangle$ consists of points whose projections in $X$ live inside the open ball around $z_{v}$ and whose heights in $cX$ live in the interval $(t_{v}-1,t_{v}+1)$. It is clear that these projections also live in the open ball around $\phi_{h,h-r}(z_{v})$ and their heights divided by $2^{r}$ are in the interval $(p_{r}(t_{v})-1,p_{r}(t_{v})+1)$ where $p_{r}(t_{v})$ is the closest integer to $\frac{t_{v}}{2^r}$. 
Therefore we have
\begin{align*}
is_{r}R \langle gst(z_v,t_v) \rangle \subset \langle gst(\phi_{h,h-r}(z_v),p_{r}(t_v)) \rangle, 
\end{align*}  
where $\phi_{h,h-r}(z_v)$ is identified with its image $\phi_{h,h-r-1}(z_v)$ if $p_{r}(t_v) = 2^{h-r}$. \\

On the other hand, let $D_{r}$ denote the map on the telescope $M$ which divides heights by $2^{r}$. It is defined as follows: for $(x,t)\in |\mathcal{U}_{h}| \times (2^h,2^{h+1}]$ with $h\geq r$ we have $D_{r}(x,t) =  (\phi_{h,h-r}(x),\frac{t}{2^{r}})$. Otherwise we have $D_{r}(x,t) = (x_0,1)$. There is a homotopy $\mathbf{D}^{r}: M\times [0,1]\rightarrow M$ from the identity to $D_{r}$ and we have 
\begin{align*}
D_{r}\langle gst(z_{v},t_{v})\rangle \subset \langle gst(\phi_{h,h-r}(z_{v}),p_{r}(t_{v})) \rangle. 
\end{align*}

If $t_{v}=2^h$, recall that from the definition of geometric stars we have
\begin{align*}
&is_{r}R \langle gst(z_{v},t_{v})\rangle \\
&= is_{r}(\cup_{z\in \phi_{h}^{-1}(z_{v})} R_h \langle st(z) \rangle \times (2^h, 2^h+1)) \bigcup is_{r} (R_{h-1}\langle st(z_{v})\rangle \times (2^{h}-1,2^h])\\
&\subset i(\cup_{z\in \phi_{h}^{-1}(z_{v})} R_{h} \langle st(z) \rangle \times (2^{h-r}, 2^{h-r}+1)) \bigcup i (R_{h-1}\langle st(z_{v})\rangle \times (2^{h-r}-1,2^{h-r}])\\
&\subset \cup_{z\in \phi_{h}^{-1}(z_{v})}  \langle st(\phi_{h,h-r}(z)) \rangle \times (2^{h-r}, 2^{h-r}+1) \bigcup \langle st(\phi_{h-1,h-r-1} (z_{v}))\rangle \times (2^{h-r}-1,2^{h-r}]\\
&\subset \cup_{z\in \phi_{h-r}^{-1}(\phi_{h-1,h-r-1}(z_{v}))}  \langle st(z) \rangle \times (2^{h-r}, 2^{h-r}+1) \bigcup \langle st(\phi_{h-1,h-r-1} (z_{v}))\rangle \times (2^{h-r}-1,2^{h-r}]\\
&= \langle gst(\phi_{h-1,h-r-1}(z_{v}), p_{r}(t_{v}))\rangle. 
\end{align*} 
This comes from the fact that if $z\in \phi_{h}^{-1}(z_v)$ then  
\begin{align*}
\phi_{h,h-r}(z)=\phi_{h-1,h-r}(z_{v})\in \phi_{h-r}^{-1}(\phi_{h-1,h-r-1}(z_v)). 
\end{align*}
In this case we have also that 
\begin{align*}
D_{r}\langle gst(z_{v},t_{v})\rangle \subset \langle gst(\phi_{h-1,h-r-1}(z_{v}),p_{r}(t_{v})) \rangle. 
\end{align*}
This shows that $is_{r}Rfs_{\gamma}$ and $D_{r}f s_{\gamma}$ have the same geometric simplicial approximation. These can always be chosen to agree with $(is_{r}b_{\omega s_{\gamma}, \omega})^{\sim}$ on the boundary of $U$. By point 2 of  Proposition \ref{geosa}, $\widetilde{D_{r}f s_{\gamma}}$ is homotopic to $D_{r}f s_{\gamma}$. We obtain 
\begin{align*}
(is_{r}Rfs_{\gamma})^{\sim} = \widetilde{D_{r}f s_{\gamma}} \simeq B D_{r}f s_{\gamma} \simeq B f s_{\gamma} \simeq  B f, 
\end{align*}
where $B$ refers to a (different in each line) change of base ray with image in $\omega$, and the homotopies are base ray preserving. Since the change of base ray $b_{\omega_r,\omega}(is_{r}b_{\omega s_{\gamma}, \omega})^{\sim}B$ has image in $\omega$, it is homotopically trivial. \\

Therefore, $\theta\lambda[f]$ is represented by a map which is properly homotopic to $f$ when restricted to $[0,1]^n \times [2^j,\infty)$. By Lemma \ref{endname}, this is sufficient to show $\theta\lambda[f]=[f]$. This concludes the proof of Theorem \ref{isoomega} for $n\geq 1$. \\

For $n=0$, recall that $\lambda: \pi^e_{0}(M,\omega)\rightarrow \pi^c_{0}(cX,\omega)$ is the composition $R_{\ast} \circ \Phi$, ie. $\lambda[\tau] = [R \tau s]$ for a suitable shrinking map $s$. We define $\theta: \pi^c_{0}(cX,\omega)\rightarrow \pi^e_{0}(M,\omega)$ as $\theta[\tau] = [\widetilde{is_{r}\tau}]$ for sufficiently large $r$. The proof that $\theta$ and $\lambda$ are well-defined and inverse to each other is analogous to the $n\geq 1$ case.

\subsection{$\varprojlim^1$ sequence}

\begin{definition} Let $Y$ be a strongly locally finite CW complex which is path-connected. A \textit{finite filtration} $\mathcal{L} = \{L_{i}\}_{i\in \mathbb{N}}$ of $Y$ consists of a sequence of finite, full subcomplexes $L_{1}\subset L_{2}\subset \dots$ such that $Y = \cup_{i\in \mathbb{N}} L_{i}$. A continuous, proper base ray $\omega: [1,\infty)\rightarrow Y$ is \textit{well-parametrised} with respect to $\mathcal{L}$ if $\omega(i) \subset Y \oset{c}{-} L_i$ for all $i$, where $Y \oset{c}{-} L_i$ refers to the CW complement of $L_i$, ie. the largest subcomplex of $Y$ which has $0$-skeleton the vertices of $Y\setminus L_i$. 
\end{definition}

\begin{prop}(Prop $17.4.1.$ and $16.1.4.$  in \cite{geoghegan2007topological}) \label{lim1absolutegeq1} Let $Y$ be a strongly locally finite CW complex which is path-connected. If $\mathcal{L} = \{L_i\}_{i\in \mathbb{N}}$ is a finite filtration of $Y$ and $\omega$ is well-parametrised wrt $\mathcal{L}$, then there is a natural short exact sequence of groups
\begin{align*}
0\rightarrow {\varprojlim}^1  \pi_{n+1}(Y \oset{c}{-} L_i,\omega(i))  \rightarrow \pi^{e}_{n}(Y,\omega) \rightarrow \varprojlim \pi_{n}(Y \oset{c}{-} L_i,\omega(i)) \rightarrow 0
\end{align*} 
for $n\geq 1$. For $n=0$, there is a natural short exact sequence of pointed sets
\begin{align*}
 {\varprojlim}^1  \pi_{1}(Y \oset{c}{-} L_i,\omega(i))  \hookrightarrow \pi^{e}_{0}(Y,\omega) \twoheadrightarrow \varprojlim \pi_{0}(Y \oset{c}{-} L_i,\omega(i)). 
\end{align*}
\end{prop}

The $n\geq 1$ case is proven in \cite{lange2026coarsehomotopytheoryshape} (Theorem $5.10$); the proof for $n=0$ is in Chapter $16$ of \cite{geoghegan2007topological}. \\

Consider the finite filtration $\{M_{[1,2^{h}]}\}_{h\in \mathbb{N}}$ of $M$. The CW complement of $M_{[1,2^{h}]}$ is $M_{[2^{h}+1,\infty)}=: M_{h}$. The base ray $\omega'(t) = \omega(2^{t}+1)$ is well-parametrised with respect to $\{M_{[1,2^{h}]}\}_{h\in \mathbb{N}}$ and properly homotopic to $\omega$. Therefore for $n\geq 1$ we have 

\begin{figure}[H]
\center
\begin{tikzcd} [sep = .5 cm]
0 \arrow [r] & {\varprojlim}_{h}^1  \pi_{n+1}(M_{h},\omega(2^h+1))  \arrow [r]  & \pi^{e}_{n}(M,\omega) \arrow [r]& \varprojlim_h \pi_{n}(M_h,\omega(2^h+1))\arrow [r] &0, 
\end{tikzcd}
\end{figure}
where the bonding maps $\iota_{h+1}: \pi_{n}(M_{h+1}, \omega(2^{h+1}+1))\rightarrow \pi_{n}(M_{h}, \omega(2^{h}+1))$ are induced by inclusion, followed by a change of base point. \\

The projection $\mathfrak{q}_{2^{h}+1}: (M_{h}, \omega(2^{h}+1))\rightarrow (|\mathcal{U}_{h}| \times \{2^{h}+1\}, \{x_0\} \times \{2^{h}+1\})$ is a deformation retract and the inverse systems $\{ \pi_{n}(M_{h}, \omega(2^{h}+1)), \iota_{h+1};\mathbb{N}\}$ and $\{ \pi_{n}(|\mathcal{U}_{h}|, x_0), \phi_{h+1}; \mathbb{N}\}$ are pro-isomorphic.  Combined with the isomorphism $\pi^c_{n}(cX,\omega) \cong \pi^e_{n}(M,\omega)$ from Theorem \ref{isoomega}, we have 
\begin{align*}
0\rightarrow {\varprojlim_h}^1  \pi_{n+1}(|\mathcal{U}_{h}|,x_0) \rightarrow \pi_{n}^{c}(cX,\omega) \rightarrow {\varprojlim}_{h}  \pi_{n}(|\mathcal{U}_{h}|,x_0) \rightarrow 0, 
\end{align*}
as required. A similar argument applies to $n=0$. This concludes the proof of Theorem  \ref{maintheorem}. 

\section{Shape Theory}

Let HCW be the homotopy category of spaces with the homotopy type of a CW complex. We call an object in HCW a \textit{CW space} and an object in the pro-category pro-HCW an \textit{inverse CW system}. 

\begin{definition} \cite{morita1975shapes} \label{systemassocX} An inverse CW system $\mathcal{X} = \{X_{\alpha}, [\phi_{\alpha',\alpha}]; \mathcal{A}\} $ is said to be \textit{associated with} a topological space $X$ if there are homotopy classes of continuous maps $[p_{\alpha}]: X\rightarrow X_{\alpha}$, $\alpha\in \mathcal{A}$, satisfying the following conditions:
\begin{enumerate}
\item $[p_{\alpha}] = [\phi_{\alpha',\alpha}] [p_{\alpha'}]$ for all $\alpha \leq \alpha'$;
\item for any CW space $P$ and any homotopy class $[f]: X\rightarrow P$, there exist an $\alpha\in  \mathcal{A}$ and a homotopy class $[h_{\alpha}]: X_{\alpha}\rightarrow P$ such that $[h_{\alpha}][p_{\alpha}] = [f]$;
\item if $[h] [p_{\alpha}] = [h'] [p_{\alpha}]$ for two homotopy classes $[h],[h']: X_{\alpha}\rightarrow P$, then there exists an index $\alpha'\geq \alpha$ such that $[h][\phi_{\alpha',\alpha}] = [h'] [\phi_{\alpha',\alpha}]$. 
\end{enumerate} 
We call such a system $\mathcal{X}$ a \textit{shape expansion} of $X$.
\end{definition}

Analogously, we say that an inverse CW system $\mathcal{X} = \{(X_{\alpha},x_{\alpha}), [\phi_{\alpha',\alpha}]; \mathcal{A}\} \in$ pro-HCW$_{\ast}$ is associated to the pointed topological space $(X,x_0)$ if all the maps and homotopies in the above definition are pointed. We call $\mathcal{X}$ a \textit{pointed shape expansion} of $(X,x_0)$. \\

The inverse sequence $\{(|\mathcal{U}_{h}|,x_0), \phi_{h+1}; \mathbb{N}_{0}\}$ is a pointed shape expansion of $(X,x_0)$. Any two pointed shape expansions are isomorphic in pro-HCW$_{\ast}$ and we call this pro-isomorphism class the (pointed) \textit{shape} of $(X,x_0)$. There are functors
\begin{align*}
\pi_n: \text{pro-HCW}_{\ast}\rightarrow \text{pro-Gp}
\end{align*}
(pro-Set$_{\ast}$ for $n=0$) whose $\varprojlim$ and $\varprojlim^1$ correspond to the terms in Theorem \ref{maintheorem}. Therefore, $\pi^c_{n}(cX,\omega)$ is a pointed shape invariant of $(X,x_0)$ and can be computed using \textit{any} shape expansion.  In particular, let $(X,x_0)=\varprojlim_{k} (X_{k},x_k)$ be the limit (in Top$_{\ast}$) of an inverse sequence $\mathcal{X}=\{(X_{k},x_k),\phi_{k+1,k};\mathbb{N}\}$ of CW spaces. By Theorem $1.9$ of \cite{morita1975shapes}, $\mathcal{X}$ is a pointed shape expansion of $(X,x_0)$. \\

If $X$ is already a CW space, the constant system is a shape expansion:

\begin{cor} \label{good} Let $X$ be a compact metric space with the homotopy type of a CW complex. Let $x_0\in X$, $\omega$ the standard parametrisation of $c\{x_0\}$, $n\geq 0$. There is an isomorphism
\begin{align*}
\pi_{n}^{c}(cX,\omega)\cong \pi_{n}(X,x_0). 
\end{align*}
\end{cor}

\subsection{Examples}

\begin{enumerate}
\item \textbf{Cantor set}:  Viewing points as elements of $\{0,1\}^{\mathbb{N}}$, the $2$-adic metric on the Cantor set $\mathcal{C}$ results in $|\mathcal{U}_{h}|$ being a disjoint union of $2^{h}$ points. Let $x_0$ be the $0$ sequence. Then $\pi_{0}^{c}(c\mathcal{C},\omega) = \mathcal{C}$ and all higher coarse homotopy groups vanish.
\item \textbf{Warsaw circle}: $S_{W}\subset \mathbb{R}^2$ is defined as
\begin{align*}
S_{W} &:=  \{(x,sin(\frac{\pi}{x}))\,|\, 0<x<1\} \cup (\{0\} \times [-1,1]) \cup \\
& \{(x,y)\,|\, (x-\frac{1}{2})^2 +(y+\frac{15}{16})^2= (\frac{17}{16})^2, y\leq 0\},
\end{align*}
equipped with the subspace metric. For $\varepsilon>0$ sufficiently small, the open $\varepsilon$-neighbourhood of $S_{W}$ is homotopy equivalent to $S^1$. Therefore for any $x_0\in S_W$, we have $\pi_{1}^{c}(cS_{W},\omega)\cong \mathbb{Z}$, $\pi_{0}^{c}(cS_{W},\omega)\cong \{[\omega]\}$ and all higher coarse homotopy groups vanish. 
\item \textbf{Dyadic solenoid}: The dyadic solenoid $\Lambda$ is the limit of the inverse sequence $\{X_{k}, p_{k+1};\mathbb{N}\}$ where each $X_{k}$ is a copy of $S^1$ and each bonding map $p_{k+1}: X_{k+1}\rightarrow X_{k}$ is given by the squaring map $e^{i\theta}\mapsto e^{2i\theta}$. Let $(\Lambda, x_0)= \varprojlim_{k} (X_{k},1)$. We have 
\[ \pi_{n}^{c}(c\Lambda,\omega) \cong \begin{cases} 
        0 & n\geq1 \\ 
        \mathbb{R} & n=0,\\
       \end{cases}
    \]
where $\mathbb{R}$ corresponds to $\varprojlim^1_{k}\pi_{1}(X_{k},1)$ (Example $17.7.2.$ in \cite{geoghegan2007topological}). 

\item \textbf{Hawaiian earring}: The Hawaiian earring $\mathbb{H}=\vee _{j\in \mathbb{N}} S^1_{j}$ is the infinite wedge of shrinking circles embedded in $\mathbb{R}^2$ with wedge point $x_0$. We have that  $(\mathbb{H},x_0) = \varprojlim_{k} (S^1_{\leq k},x_0)$ , where  $S^1_{\leq k} = \vee_{j=1}^{k} S^1_j$ and the bonding maps $\phi_{k+1,k}: S^1_{\leq k+1}\rightarrow S^1_{\leq k}$ collapse the last $S^1$ to $x_0$. We obtain
\[ \pi_{n}^{c}(c\mathbb{H},\omega) \cong \begin{cases} 
        0 & n\geq 2 \\ 
 \varprojlim_k F_{k} & n= 1 \\
        \{\ast\} & n=0.\\
       \end{cases}
    \]
\item \textbf{Strange wedge}: \textit{The coarse homotopy groups of $cX$ can  depend on the choice of base point.} Consider $X = \Lambda \vee S^1$, the wedge of the dyadic solenoid and a circle with wedge point $x_0$. Choosing another point $x_1 \in \Lambda$, one can show that $\pi_{n}^c(cX,c\{x_0\}) \cong \pi_{n}^c(cX,c\{x_1\})$ for $n\neq 1$ but
\begin{align*}
\pi_{1}^c(cX,c\{x_0\})  &\cong \mathbb{Z},\\
\pi_{1}^c(cX,c\{x_1\}) &\cong 0.
\end{align*}
See Example 4 of Ch. II §3.3 in \cite{mardesic1982shape} for details. 
\item \textbf{Random groups}:  Under a suitable definition of randomness (\cite{gromov1992asymptotic} Section 9.B,  \cite{dahmani2011random} Theorem $1.4$), a random, finitely presented, infinite group $G_{ran}$ is Gromov-hyperbolic with boundary homeomorphic to the Menger sponge $\mathbb{M}$. By Theorem $1.1$ of \cite{Fukaya_2018}, $G_{ran}$ is coarsely homotopy equivalent to $c\mathbb{M}$. $(\mathbb{M},x_0)$ is the inverse limit of a sequence of 
$4$-valent graphs $\{X_h,x_h\}_{h\in \mathbb{N}}$, where each $X_h$ has $2\cdot 4^h$ vertices. We obtain
\[ \pi_{n}^{c}(G_{ran},\omega) \cong \begin{cases} 
       0 &n\geq 2  \\
        {\varprojlim}_{h}  F_{c_{h}} & n=1 \\ 
        \{\ast\} & n=0,\\
       \end{cases}
    \]
where $c_{h} =2\cdot 4^{h}+1$, and the bonding maps $\psi_{h+1,h}: F_{c_{h+1}} \rightarrow F_{c_{h}}$ are the canonical projection. See \cite{fischer2013word} for details.

\end{enumerate} 
%

\section{References}

\renewcommand\refname{}
\vspace*{-15pt}
\bibliographystyle{alpha}
\bibliography{bibliography.bib}

\newpage

\thispagestyle{empty}

\end{document}